\documentclass[conference]{IEEEtran}

\IEEEoverridecommandlockouts
\usepackage{cite}
\usepackage{amsmath,amssymb,amsfonts}
\usepackage{amsthm}
\usepackage{algorithm}
\usepackage{algorithmic}
\usepackage{graphicx}
\usepackage{textcomp}
\usepackage{xcolor}
\usepackage{booktabs}
\usepackage{multirow}
\usepackage{subcaption}
\usepackage{mathtools}
\usepackage{bm}
\usepackage{cleveref}
\usepackage{enumitem}

\usepackage{tikz}
\usetikzlibrary{arrows.meta,positioning,calc}
\usepackage{pgfplots}
\pgfplotsset{compat=1.16}

\newtheorem{definition}{Definition}
\newtheorem{assumption}{Assumption}
\newtheorem{theorem}{Theorem}
\newtheorem{corollary}{Corollary}
\newtheorem{proposition}{Proposition}
\theoremstyle{remark}
\newtheorem{remark}{Remark}

\newtheorem{lemma}{Lemma}

\makeatletter
\newcommand{\manuallabel}[2]{\begingroup
  \protected@edef\@currentlabel{#2}%
  \@ifundefined{cref@currentlabel}{}{\protected@edef\cref@currentlabel{[line][#2][]#2}}%
  \label{#1}\endgroup}
\makeatother

\begin{document}

\title{Relaxed inexact ADMM for semi-distributed generalized Nash equilibrium seeking %
\thanks{The research of Lingling Xu was supported by the National Key R\&D program of China under grant 2023YFA1009300. The research of Xiaoxi Jia and Manuel Schaller was supported by the European Social Fund Plus (ESF Plus) and the Free State of Saxony through the project MORE-KIBA (Project No. 100779486).}
}
\author{
\IEEEauthorblockN{Xiaoxi Jia\IEEEauthorrefmark{1},
Manuel Schaller\IEEEauthorrefmark{1}, and
Lingling Xu\IEEEauthorrefmark{2}\thanks{Corresponding author: Lingling Xu.}}
\IEEEauthorblockA{\IEEEauthorrefmark{1}Faculty of Mathematics,
Chemnitz University of Technology\\
\{xiaoxi.jia, manuel.schaller\}@math.tu-chemnitz.de}
\IEEEauthorblockA{\IEEEauthorrefmark{2}School of Mathematical Sciences,
Key Laboratory of NSLSCS, Ministry of Education,\\
Nanjing Normal University\\
xulingling@njnu.edu.cn}
}

\maketitle

%%%%%%%%%%%%%%%%%%%%%%%%%%%%%%%%%%%%%%%%%%%%%%%%%%%%%%%%%%%%%

\begin{abstract}
This paper proposes a relaxed inexact consensus alternating direction method of multipliers (RIC-ADMM) for semi-distributed generalized Nash equilibrium problems with shared constraints and partial-decision information, where a central coordinator broadcasts a common price, thereby avoiding price discrimination. The proposed method adopts inexact primal updates and performs relaxation on both the primal variables and the consensus multipliers, whereas the multipliers of the shared constraints are updated using a separate relaxation parameter. Under standard assumptions, RIC-ADMM converges to the variational generalized Nash equilibrium for all the relaxation parameters covering both under- and over-relaxation, and we establish a worst-case $\mathcal O(1/k)$ rate for the successive differences of the iterates in a non-ergodic sense.  Moreover, we present an explicit termination criterion for RIC-ADMM.  If the corresponding residual vanishes, the current iterate is a KKT point of the original problem, and for any given positive tolerance \(\epsilon\), this stopping criterion can be satisfied within \(\mathcal O(1/\epsilon^2)\) iterations. Numerical tests on multi-robot placement and on networked Cournot games demonstrate that RIC-ADMM with suitable choices of the relaxation parameters outperforms the non-relaxed variant and the forward-backward method in terms of  the number of iterations  and CPU runtime.
\end{abstract}


%%%%%%%%%%%%%%%%%%%%%%%%%%%%%%%%%%%%%%%%%%%%%%%%%%%%%%%%%%%%%

\section{Introduction}
\label{sec:introduction}
Generalized Nash equilibrium problems (GNEPs) provide an important modeling framework for multi-agent decision-making under coupled constraints. Unlike in classical Nash equilibrium problems, the strategy set of each player in a GNEP depends on the other players' decisions. This feature makes GNEPs well suited for modeling a variety of applications, including resource allocation, oligopolistic markets \cite{jian2019distributed,wang2021distributed}, and multi-robot placement \cite{yin2026fully}.

However, in large-scale networked systems, computing a generalized Nash equilibrium (GNE) centrally is often impractical due to high communication costs, privacy concerns, and computational complexity. Hence, distributed GNE seeking, where each player exchanges information only with its neighbors over a communication network, has attracted increasing attention since it avoids global information exchange and thus substantially reduces communication overhead. 

For fully distributed GNE seeking with partial-decision information \cite{pavel2019distributed,bianchi2022fast}, each player maintains a local multiplier copy corresponding to the shared constraints. Consensus protocols over the network align these local variables, potentially inducing price discrimination during the iterations. 
To alleviate the price discrimination,   a central coordinator is allowed to broadcast the common price, i.e., the common multiplier associated with the shared constraints, to all players, while each player still updates its own strategy using the information from its neighbors. A GNEP with this setting is called   a \textit{semi-distributed} or \textit{semi-decentralized} GNEP \cite{belgioioso2021semi}. 

%\coauthornote{(i) A coordinator that broadcasts a common multiplier is the established \emph{semi-decentralized} setting, e.g., G.~Belgioioso and S.~Grammatico, ``Semi-decentralized generalized Nash equilibrium seeking in monotone aggregative games,'' arXiv:2003.04031 (please check the journal version). Reviewers will ask how ``semi-distributed'' relates to it: keep the term and cite/position against this line of work, or adopt ``semi-decentralized''? (ii) The literature on GNE seeking under partial-decision information is missing, e.g., L.~Pavel, IEEE TAC, 2020 (DOI 10.1109/TAC.2019.2922953), and M.~Bianchi, G.~Belgioioso, S.~Grammatico, Automatica 136:110080, 2022. (iii) In fully distributed methods, the local multiplier copies agree at the equilibrium anyway; should we state explicitly that the coordinator removes price discrimination \emph{during} the iterations?}

The alternating direction method of multipliers (ADMM) is widely adopted for distributed optimization due to its ability to exploit separable structures and handle consensus constraints \cite{chang2014multi,teixeira2015admm,xu2017adaptive}. Nevertheless, its applications to distributed equilibrium seeking remain limited.  The  difficulty lies in the game structure:  each player minimizes a private objective that depends on the other players' strategies. In general, a GNEP admits no common cost function, which the direct application of standard ADMM requires. Indeed, a direct extension of ADMM to GNEPs may  fail to converge even in two-player games \cite{boergens2021admm}. While ADMM-based algorithms for distributed Nash equilibrium computation have been developed in \cite{salehisadaghiani2017distributed,shi2017lana}, only a few ADMM-type methods are available for distributed GNEPs \cite{jian2019distributed}.

In this paper, we propose a relaxed inexact ADMM for semi-distributed GNEPs under partial-decision information. The main techniques and contributions are summarized as follows.
\begin{enumerate}
    \item \textit{Inexact scheme:} Instead of minimizing its augmented Lagrangian function exactly, each player minimizes an approximation of it in which its cost function is linearized. This is particularly useful when the local objectives have complicated structures, which make the subproblems difficult to solve exactly. This technique has been adopted in \cite{chang2014multi} for distributed optimization; its extension to GNEPs is nontrivial since no common objective is available to certify convergence.
   \item \textit{Relaxation strategy:}  We introduce a common relaxation parameter $\gamma$ into the updates of the primal variables and the multipliers associated with the consensus constraints.  This modification does not require any additional communication rounds, gradient evaluations, or local subproblem solves. The proposed algorithm is guaranteed to converge provided that $\gamma$ satisfies the condition in \Cref{Thm:conv}; the analysis covers both under-relaxation ($\gamma<1$) and over-relaxation ($\gamma>1$).
    
    For the update of the multiplier associated with the shared constraints, we adopt a similar technique, where a parameter $\theta$ scales the step size of the multiplier update. We show that the proposed algorithm converges for any $\theta\in (0,2)$,  whereas classical two-block ADMM with Glowinski's relaxation requires $\theta\in\big(0,\frac{1+\sqrt{5}}{2}\big)$ \cite{deng2016global, he2018block, li2016majorized}.

    For $\gamma =\theta=1$, the proposed algorithm reduces to its non-relaxed counterpart, i.e., the inexact ADMM extended to semi-distributed GNEPs.
    
    \item \textit{Explicit termination criterion:} We design an explicit termination criterion for RIC-ADMM that measures the quality of the current iterate, in contrast to the algorithms in \cite{yin2026fully, salehisadaghiani2017distributed, salehisadaghiani2017generalized, yi2019operator}. If the associated residual vanishes, the current iterate is a KKT point of the original problem. Moreover, for any positive tolerance 
    \(\epsilon\), this criterion can be satisfied within
    $\mathcal O(1/\epsilon^2)$ iterations.

\end{enumerate}

%\coauthornote{\textbf{Please pick one terminology for $\gamma$ and $\theta$.} The paper currently uses several words for the same parameters: ``relaxation parameter'' (contribution~2, \Cref{Sec:alg}, \Cref{Sub:conc}), ``extrapolation'' (abstract, \Cref{Alg} Step~1, \Cref{Set:Num}, \Cref{Sub:conc}), ``acceleration/accelerated'' (title, \Cref{Sec:alg}), ``scaled dual update'' (contribution~3), and ``damping'' ($\theta=0.4$ in \Cref{Set:Num}). Options: (a)~\emph{relaxation parameters} $\gamma,\theta\in(0,2)$ throughout, with under-relaxation for values below~1 and over-relaxation above~1; this matches the ADMM literature (Eckstein--Bertsekas, Boyd et al.~\S3.4.3, Glowinski's relaxation factor for $\theta$) and the update $x^i(k)=x^i(k-1)+\gamma(y^i(k)-x^i(k-1))$, which is an extrapolation only for $\gamma>1$; (b)~\emph{extrapolation parameters}, which suggests inertial/momentum schemes and only fits values above~1; (c)~neutral \emph{step-size parameters}. Suggestion: (a), and use ``acceleration'' only for the observed speed-up. \textbf{Related: the title.} ``Accelerated'' usually signals an improved rate (e.g., Nesterov-type $\mathcal O(1/k^2)$), but the proven rate is the same $\mathcal O(1/k)$ as for $\gamma=1$; reviewers may object. Options: keep ``Accelerated'' and say in the introduction that it refers to the empirical speed-up, or use ``Relaxed'' / ``Over-relaxed'' inexact ADMM.}

This paper is organized as follows:  \Cref{Sec:ProbFormu} formulates the generalized Nash equilibrium
problem (with consensus constraints) and presents the necessary
preliminaries. \Cref{Sec:alg} introduces the relaxed inexact
ADMM, and \Cref{Sec:Conv} establishes its convergence.
\Cref{Set:Num} presents numerical experiments to evaluate the
proposed method. Finally, concluding remarks are
given in \Cref{Sub:conc}.

\section{Problem Formulation}\label{Sec:ProbFormu}

In this paper, we consider a GNEP with $N$ players and denote the set of players by $V=\{1,\ldots,N\}$. For each player $i\in V$, let $\Omega_i\subseteq\mathbb R^{n_i}$ be its strategy set and $J_i:\mathbb R^n\to\mathbb R$ be its cost function, where
\[
\Omega:=\prod_{i\in V}\Omega_i\subseteq\mathbb R^n,
\qquad
n:=\sum_{i\in V}n_i.
\]
Let $x_i\in\Omega_i$ denote the strategy of player $i$ and
$x_{-i}\in\Omega_{-i}:=\prod_{j\in V\setminus\{i\}}\Omega_j$ denote
the strategies of the remaining players. Consequently, $x=(x_i,x_{-i})\in\Omega$.
Given the decisions of all the other players $x_{-i}$, player $i$ aims to minimize its cost function $J_i(x_i, x_{-i})$ over its feasible strategies. The optimization problem of player $i$ is formulated as
\begin{equation}\label{Eq:P} \tag{P}
\min_{x_i} J_i(x_i, x_{-i})
\quad
\text{s.t. } x_i \in \Omega_i, \ Bx-b = 0,
\end{equation}
where $B:=[B_1, \ldots, B_N] \in \mathbb R^{m \times n}$ and $b\in \mathbb R^m$. The equality constraint is a joint affine (and hence convex)  constraint. Each matrix $B_i\in \mathbb R^{m \times n_i}$ specifies how the strategy of player $i$ affects the coupling constraints.

In a GNEP, the decisions of all players are mutually dependent. A GNE is reached when all players' decisions are simultaneously optimal, i.e., no player can decrease its cost by unilaterally changing its decision; see \cite{facchinei2010generalized}. The corresponding definition is as follows:
\begin{definition}\label{Def:GNE}
   A point $x^*\in \Omega$ with $Bx^*=b$ is called a generalized Nash equilibrium (GNE) of \eqref{Eq:P} if
   \begin{equation*}
       J_i(x_i^*, x_{-i}^*) \leq J_i(x_i, x_{-i}^*) \quad \forall x_i\in \mathcal X_i (x^*_{-i})\ \forall i\in V
    \end{equation*}
with $\mathcal X_i (x^*_{-i}):=\{x_i\in \Omega_i \,|\, B_ix_i = b-\sum_{j\neq i} B_j x^* _j \}$.
In particular, $x^*\in \Omega$ satisfying $Bx^*=b $ is called a variational equilibrium (v-GNE) of \eqref{Eq:P} if it solves $\operatorname{VI}(\mathcal X,F)$,
i.e.,
\[
\left\langle F(x^*),x-x^*\right\rangle\geq0
\qquad \forall x\in\mathcal X,
\]
where $F(x):=\operatorname{col}
\left(\nabla_iJ_i(x)\right)_{i\in V}$ denotes the pseudo-gradient and ${\mathcal X:=\{x\in \Omega \,|\, Bx=b\}}$.
\end{definition}

To guarantee the existence of a v-GNE, we impose the following assumption.
\begin{assumption}\label{Ass:problem}
 For each $i\in V$,
 \begin{itemize}
       \item $ \Omega_i \subset \mathbb R^{n_i}$ is compact and convex,
      \item $J_i(\cdot, x_{-i})$ is convex for each fixed $x_{-i} \in \Omega_{-i}$, and $\nabla_i J_i$ is continuous on $\mathbb R^n$.
  \end{itemize} 
   Moreover, the following relative-interior constraint qualification holds:
\begin{equation*}
   \operatorname{ri}(\Omega)
   \cap
\{x\in \mathbb R^n \,|\, Bx=b\}
 \neq\varnothing.
\end{equation*}
\end{assumption}
Under \Cref{Ass:problem}, $x^*$ is a v-GNE of \eqref{Eq:P} if and only if it satisfies the corresponding variational KKT condition \cite{facchinei2007variational,facchinei2010generalized}, namely, there exists a common multiplier $\lambda^*\in\mathbb R^m$
such that
\[
\begin{aligned}
&0\in\nabla_iJ_i(x^*)+B_i^T\lambda^*
+\mathcal N_{\Omega_i}(x_i^*),
\qquad \forall i\in V,\\
&Bx^*=b.
\end{aligned}
\]

This paper considers semi-distributed generalized Nash equilibrium seeking, in which each player communicates its strategy only with its neighbors over a network rather than with all players in the game. Therefore, to compute a GNE in the sense of \Cref{Def:GNE}, each player needs to estimate the strategies of the players to which it is not directly connected. For each $i,j\in V$, let $x_j^i$ denote player $i$'s estimate of player $j$'s strategy; in particular, $x_i^i=x_i$. Define
\[
x^i:=\operatorname{col}(x_1^i,\ldots,x_N^i)
\in\mathbb R^n,
\enspace
\underline{x}:=\operatorname{col}(x^1,\ldots,x^N)\in\mathbb R^{nN}.
\]
We consider an undirected \emph{communication graph} $G(V,\mathcal E)$ with $N$ nodes and edge set $\mathcal E \subset V \times V$, and use the following notation.
\begin{itemize}
    \item $A=[a_{ij}]_{i,j\in V}$: adjacency matrix with $a_{ij}=a_{ji}$, $a_{ii}=0$, $a_{ij}=1$ if $(i,j)\in \mathcal E$, and $a_{ij}=0$ otherwise.
    \item $N_i=\{j\in V \,|\, (i,j)\in \mathcal E \}$: set of neighbors of player $i$ in $G(V,\mathcal E)$.
    \item $D=\text{diag}(|N_i|)_{i\in V}$: degree matrix of $G(V,\mathcal E)$.
    \item $L=D-A$: Laplacian matrix; the algebraic connectivity of  $G(V,\mathcal E)$ is $\lambda_2(L)$.
\end{itemize}

\begin{assumption}\label{Ass:connectedGraph}
    The communication graph $G(V,\mathcal E)$ is undirected and connected.
\end{assumption}
This assumption enables consensus among players' strategy estimates, which is fundamental to distributed generalized Nash equilibrium seeking. Motivated by \cite{mateos2010distributed}, GNEPs with partial-decision information can be reformulated by introducing consensus constraints as
\begin{equation}\label{Eq:consensusGNEP}
    \begin{aligned}
        \min_{x^i_i} \ & J_i(x^i_i, x^i_{-i}) \\
        \text{s.t.} \ & x^i_i\in \Omega_i, \ Bx^i = b,\\
                      & x^s = t^{sl} \quad \forall s\in V, \ \forall l\in N_s, \\
                      & x^l = t^{sl} \quad \forall s\in V,\ \forall l\in N_s,
    \end{aligned}
\end{equation}
where $t^{ij}\in \mathbb R^n$ is an auxiliary variable associated with the edge $(i,j)$. The consensus constraints enforce agreement between each player and its neighbors. Since the communication graph is connected by \Cref{Ass:connectedGraph}, local consensus over each edge implies global consensus throughout the network, namely, $x^1=x^2=\ldots=x^N$. %In this case, the optimization problems \eqref{Eq:consensusGNEP} and \eqref{Eq:P} are equivalent \cite[Proposition~1]{mateos2010distributed}.
\section{Algorithm}\label{Sec:alg}
For each player $i\in V$, consider the augmented Lagrangian function of \eqref{Eq:consensusGNEP} 
\begin{equation}\label{Eq:ALM}
\begin{aligned}
    &\mathcal L_{i} \left(x_i^i, \lambda, \{t^{sl}\}, \{u^{sl}, v^{sl}\}; c\right)\\
    &:= J_i(x^i_i, x^i_{-i}) + {\lambda}^T(Bx^i-b)+\frac{c}{2}\|Bx^i-b\|^2\\
    &\quad+ \sum_{s\in V}\sum_{l\in N_s}\Big({u^{sl}}^T(x^s-t^{sl}) + {v^{sl}}^T(x^l-t^{sl})\Big)\\
    &\quad+\frac{c}{2} \sum_{s\in V}\sum_{l\in N_s} \Big(\|x^s-t^{sl}\|^2+ \|x^l-t^{sl}\|^2\Big),
    \end{aligned}
\end{equation}
where $\lambda\in \mathbb R^m$ denotes the Lagrange multiplier associated with the equality constraint $Bx^i=b$, $\{u^{sl}, v^{sl}\}_{s\in V, \ l\in N_s}$ are the Lagrange multipliers associated with the corresponding consensus constraints, and $c>0$ is the penalty parameter. %Regarding the quadratic augmentation associated with the joint equality constraint, we adopt the more restrictive component-wise formulation and penalize only player $i$'s local residual $B_ix_i^i-b_i$, collectively, the vanishing of these local residuals guarantees satisfstrategy of the joint equality constraint $Bx=b$.

Based on \eqref{Eq:ALM}, we now propose the relaxed inexact consensus alternating direction method of multipliers (RIC-ADMM), summarized in \Cref{Alg}.

\begin{algorithm}
\caption{RIC-ADMM for solving \eqref{Eq:P}}\label{Alg}
\begin{algorithmic}[1]
\STATE Initialize $x^i(0), y^i(0)\in \mathbb R^n$, $\lambda(0)\in \mathbb R^m$, $u^{ij}(0)=v^{ij}(0)=0$ for each player $i\in V$ and $j\in N_i$. Choose the penalty parameter $c>0$, the proximal parameter{s} $\beta_i>0$ $\forall i\in V$, extrapolation parameters
$\gamma, \theta \in(0,2)$, and a tolerance $\mathrm{\epsilon}>0$, and set $\alpha_i:=\beta_i+2c|N_i|$ $\forall i\in V$.
\FOR{$k=1,2,\ldots$}
\FOR{$i\in V$ \text{(in parallel)}}
\STATE \label{Item:multiplierupdate} Update multipliers $u^{ij}, v^{ji}, \ \forall j\in N_i:$
\begin{equation*}
    \begin{aligned}
        u^{ij}(k)&=u^{ij}(k-1)+\frac{c\gamma}{2}\left(y^i(k-1)-y^j(k-1) \right),\\
         v^{ji}(k)&=v^{ji}(k-1)+\frac{c\gamma}{2}\left(y^i(k-1)-y^j(k-1) \right)
    \end{aligned}
\end{equation*}
\STATE Update auxiliary variables:
\begin{equation}\label{Eq:y_-i}
    \begin{aligned}
        y_{-i}^i(k)={}&\frac{1}{2}\Big( x_{-i}^i(k-1)\\
        &+\frac{1}{|N_i|}\sum_{j\in N_i} x_{-i}^j(k-1)\Big)\\
        &-\frac{1}{2c|N_i|} \sum_{j\in N_i} \big( u_{-i}^{ij}(k)+v_{-i}^{ji}(k)\big),
        \end{aligned}
        \end{equation}
        \begin{equation} \label{Eq:y_i}
        \begin{aligned}
        & y_i^i(k) =\operatorname*{argmin}_{x_i^i \in \Omega_i}\ \frac{\alpha_i}{2} \big\|x_i^i-x_i^i(k-1)\big\|^2\\
        &\quad+ \frac{c}{2} \Big\|B_ix_i^i+ \sum_{j\in V, j\neq i} B_j y_{j}^i(k)-b \Big\|^2\\
        &\quad+\Big< \sum_{j\in N_i} \big(u^{ij}_i(k) +v^{ji}_i(k)\\
        &\qquad+ c(x_i^i(k-1)-x_i^j(k-1))\big)\\
        &\qquad+ \nabla _i J_i (x^i(k-1))+B_i^T\lambda(k-1),\ x^i_i\Big>
    \end{aligned}
    \end{equation}
\STATE \label{Item:explolation} Update primal variables:
\begin{equation*}
    \begin{aligned}
        x^i(k)&=x^{i}(k-1)+\gamma \left(y^i(k)-x^i(k-1) \right). % Here, we can not ask x^i_{i} to update via a projection, since we have to required the norm induced by H, the classical projection inequality fails to hold when the norm is induced by H and H is not diagonal.
    \end{aligned}
\end{equation*}
\ENDFOR
\STATE Compute
\begin{equation*}
    y(k) = \text{col} (y_i^i(k))_{i\in V}.
\end{equation*}
\STATE \label{Item:lambda} Update multiplier $\lambda$:
\begin{equation*}
  \lambda(k) = \lambda(k-1)+ c\theta\big(By(k)-b \big).
    \end{equation*}
\STATE \label{Item:stop} Compute
\begin{equation}\label{Eq:rk}
\begin{aligned}
r_k:=\max\Big\{&\max_{i\in V}\|y^i(k)-x^i(k-1)\|,\\
&\|By(k)-b\|,\\
&\max_{\{i,j\}\in\mathcal E}\|y^i(k)-y^j(k)\|\Big\}.
\end{aligned}
\end{equation}
\IF{$r_k\leq\mathrm{\epsilon}$}
    \STATE \textbf{break}
\ENDIF
\ENDFOR
\end{algorithmic}
\end{algorithm}
We now explain \Cref{Alg} in detail. The \textit{acceleration}  is incorporated in Steps~\ref{Item:multiplierupdate} and \ref{Item:explolation} through
the relaxation parameter $\gamma\in(0,2)$, which scales the updates of the consensus multipliers $u^{ij}, v^{ji}$ and of the primal variables $x^i$ based on $y^i$. In addition, the common multiplier $\lambda$ is updated in Step~\ref{Item:lambda} with a separate relaxation parameter $\theta\in(0,2)$. For $\gamma=\theta=1$, \Cref{Alg} reduces to the inexact consensus ADMM.

By Step~\ref{Item:multiplierupdate}, one has
\begin{equation*}
    u^{ij}(k)+v^{ij}(k)=  u^{ij}(k-1)+v^{ij}(k-1) \quad \forall k=1,2, \ldots{,}
\end{equation*}
which, together with the initialization $u^{ij}(0)=v^{ij}(0)=0$, yields
\begin{equation}\label{Eq:adduv=0}
     u^{ij}(k)+v^{ij}(k)=0 \quad \forall k\in \mathbb N.
\end{equation}
Moreover, the auxiliary  variable $t^{ij}(k)$ is implicitly updated by solving
\begin{equation*}
 \operatorname*{argmin}_{t^{ij}}  \mathcal L_{i} \left(x_i^i(k-1), \lambda(k-1), \{t^{sl}\}, \{u^{sl}(k), v^{sl}(k)\}; c\right){.}
\end{equation*}
A straightforward calculation together with \eqref{Eq:adduv=0} yields
\begin{equation}\label{Eq:updatet}
    t^{ij}(k)=\frac{x^i(k-1)+x^j(k-1)}{2} \quad \forall k=1,2,\cdots.
\end{equation}

In the  ADMM  of \cite{chang2014multi, salehisadaghiani2017distributed}, the primal variable is updated by exactly solving
\begin{equation*}
    \operatorname*{argmin}_{x_i^i\in \Omega_i} \mathcal L_{i} \left(x_i^i, \lambda(k-1), \{t^{sl}(k)\}, \{u^{sl}(k), v^{sl}(k)\}; c\right){.}
\end{equation*}
To obtain tractable subproblems, we instead
 replace $J_i(x_i^i, x_{-i}^i(k-1))$ by
\begin{equation}\label{Eq:approx}
\begin{aligned}
 &\left< \nabla _i J_i (x^i(k-1)), x^i_i -x^i_i(k-1)\right>\\
 &\quad+\frac{\beta_i}{2}\|x^i_i -x^i_i(k-1)\|^2,
 \end{aligned}
\end{equation}
where $\beta_i>0$ is the proximal parameter.

Substituting \eqref{Eq:updatet} and \eqref{Eq:approx} into \eqref{Eq:ALM} and discarding constant terms yields the update \eqref{Eq:y_i} of the local variable $y_i^i(k)$. The update \eqref{Eq:y_-i} of the estimates $y_{-i}^i(k)$ follows \cite[(27)]{salehisadaghiani2017distributed} and combines the previous iterate, the average of the received estimates, and a multiplier correction term.

To avoid price discrimination, all players should face the same shadow price for the shared constraint $Bx=b$. Accordingly, the multiplier $\lambda(k)$ is updated in Step~\ref{Item:lambda} by a coordinator, which broadcasts $\lambda(k)$ to all players, while all remaining steps are carried out locally via neighbor-to-neighbor communication.

%\begin{revblock}
%We assume that each player knows the coupling data $B$ and $b$, which enter its local update \eqref{Eq:y_i}, whereas its cost function $J_i$ and its strategy set $\Omega_i$ remain private. Since Step~\ref{Item:lambda} only requires the aggregate $By(k)=\sum_{i\in V}B_iy_i^i(k)$, each player may send $B_iy_i^i(k)$ instead of $y_i^i(k)$ to the coordinator. Similarly, the coordinator can evaluate $r_k$ in Step~\ref{Item:stop} from $\|By(k)-b\|$ and the scalars $\|y^i(k)-x^i(k-1)\|$ and $\max_{j\in N_i}\|y^i(k)-y^j(k)\|$ reported by the players.  
%@ Manuel: I delete this paragraph because it is not too important and  the paper exceeds the page limit.

For each $i\in V$, we define the aggregated consensus multiplier
\begin{equation}\label{Eq:wdef}
  w^i := \sum_{j\in N_i} \left(u^{ij}+v^{ji} \right).
\end{equation}
The following identity is used in the proofs of \Cref{Prop:kktx(k)} and \Cref{Thm:conv}.
\begin{lemma}\label{Lem:sumw}
Suppose that \Cref{Ass:connectedGraph} holds. Then $\sum_{s\in V} w^s(k)=0$ for all $k\in\mathbb N$.
\end{lemma}
\begin{proof}
Since the graph is undirected, $l\in N_s$ if and only if $s\in N_l$. Reindexing the second sum and using \eqref{Eq:adduv=0}, we obtain
\begin{equation*}
\begin{aligned}
\sum_{s\in V} w^s(k) &= \sum_{s\in V}\sum_{l\in N_s} u^{sl}(k) + \sum_{s\in V}\sum_{l\in N_s} v^{ls}(k) \\
&= \sum_{s\in V}\sum_{l\in N_s} \left(u^{sl}(k) + v^{sl}(k)\right) =0.
\end{aligned}
\end{equation*}
\end{proof}
%\end{revblock}

The termination criterion in Step \ref{Item:stop} is justified by the following proposition.
\begin{proposition}\label{Prop:kktx(k)}
     Suppose that \Cref{Ass:connectedGraph} holds. If $r_k=0$ in \Cref{Alg} at iteration $k$, then $x(k):=\operatorname{col}(x^i_i(k))_{i\in V}$ is a KKT point of \eqref{Eq:P}.
\end{proposition}
\begin{proof}
        The proof is given in \Cref{app:kktx(k)}.
\end{proof}

\section{Convergence Analysis}\label{Sec:Conv}
This section first collects auxiliary results in \Cref{Subsec:auxresults} and then presents the main convergence results in \Cref{subsec:mainresults}. We use the following notation:
\begin{equation}\label{Eq:notation_vector_conv}
    \begin{aligned}
   & \underline x(k) :=\operatorname{col}(x^i(k))_{i\in V}, \quad x(k):=\operatorname{col}(x^i_i(k))_{i\in V},\\
  &  \underline y(k):=\text{col}(y^i(k))_{i\in V}, \quad
        \underline w(k):=\text{col}(w^i(k))_{i\in V},\\
   & \underline \lambda(k) := \mathbf{1}_N\otimes\lambda(k), \quad  y_N(k):= \mathbf{1}_N\otimes y(k) 
    \end{aligned}
\end{equation}
for all $k\in \mathbb N$, and the matrices
\begin{equation}\label{Eq:matrices_conv}
    \begin{aligned}
       &  M:=\text{diag}(G_{n_i})_{i\in V}, \quad G_{n_i}:=\beta_i I_{n_i},\\
       &\bar G:=\text{diag}(\bar G_{n_i})_{i\in V}, \\
&\bar G_{n_i}:=
\operatorname{diag}
\left(
0_{n_1},
\ldots,
0_{n_{i-1}},
\beta_i I_{n_i},
0_{n_{i+1}},
\ldots,
0_{n_N}
\right),\\
& \underline B := \text{diag}(B_i)_{i\in V}, \quad \bar L:=L \otimes I_n, \quad B_N:=I_N \otimes B.
    \end{aligned}
\end{equation}
Finally, we define
\begin{equation}\label{Eq:E}
\begin{aligned}
E_k:=\sum_{\{i,j\}\in \mathcal E} \|y^i(k)-y^j(k)\|^2
= \underline y(k)^T \bar L \underline y(k) \qquad \forall k\in \mathbb N.
\end{aligned}
\end{equation}
\subsection{Auxiliary results}\label{Subsec:auxresults}
We recall the following elementary inequality and identity, which will be used repeatedly in the convergence analysis.

\begin{lemma}\label{Lem:identities}
Let $W$ be a symmetric positive semidefinite matrix and $\|z\|_W^2:=z^TWz$. Then, for all vectors $a,b,z$ of appropriate dimension and all $\varepsilon>0$,
\begin{align}
\langle a,b\rangle&\leq\frac{1}{2\varepsilon}\|a\|^2+\frac{\varepsilon}{2}\|b\|^2,\label{Eq:Young}\\
2\big\langle W(a-b),z-a\big\rangle&=\|b-z\|_W^2-\|a-z\|_W^2\notag\\
&\quad-\|a-b\|_W^2.\label{Eq:3pt}
\end{align}
\end{lemma}
Next, we collect some relations induced by the communication graph.
\begin{lemma}\label{Lem:graph}
Let \Cref{Ass:connectedGraph} hold. For any $k\in \mathbb N$,
\begin{enumerate}[label=(\alph*), leftmargin=*]
\item \label{Item:a}$\sum_{i\in V}\sum_{j\in N_i}\|y^i(k)-y^j(k)\|^2=2E_k$,
\item \label{Item:b} $\|\underline y(k) -y_N(k)\|^2 \leq \frac{2N}{\lambda_2(L)} E_k$.
\end{enumerate}
\end{lemma}
\begin{proof}
    \ref{Item:a} holds because every edge is counted twice. It remains to verify \ref{Item:b}. Denote $\bar y(k):=\frac{1}{N}\sum_{i\in V} y^i(k)$ for all $k\in \mathbb N$. By \eqref{Eq:E}, one has
    \begin{equation}\label{Eq:Ek_lambda2}
    \begin{split}
    E_k&=(\underline y(k)-\mathbf 1_N \otimes \bar y(k))^T \bar L (\underline y(k)-\mathbf 1_N \otimes \bar y(k)) \\
    &\geq \lambda_2(L) \sum_{i\in V} \|y^i(k)-\bar y(k)\|^2,
    \end{split}
    \end{equation}
where we use that $\bar L(\mathbf 1_N\otimes \bar y(k)) =0$ and $\sum_{i\in V} (y^i(k)-\bar y(k))=0$.
Moreover, one has
\begin{equation*}
\begin{aligned}
\|y^i(k)-y(k)\|^2&=\sum_{l\in V}\| y^i_l(k)-y^l_l(k)\|^2\\
&\leq \sum_{l\in V}\| y^i(k)-y^l(k)\|^2
\end{aligned}
\end{equation*}
and
\begin{equation*}
\sum_{i\in V}\sum_{l\in V}\| y^i(k)-y^l(k)\|^2 = 2N \sum_{i\in V}\|y^i(k)-\bar y(k)\|^2.
\end{equation*}
Together with \eqref{Eq:Ek_lambda2}, we have
\begin{equation*}
    \|\underline y(k) -y_N(k)\|^2 =\sum_{i\in V} \|y^i(k)-y(k)\|^2 \leq \frac{2N}{\lambda_2(L)} E_k.
\end{equation*}
\end{proof}

\begin{lemma}\label{Lem:Hpsd}
     Suppose that \Cref{Ass:connectedGraph} holds. Then $H:= \bar G+c \bar Q$ with $c>0$ and $\bar Q:=(A+D)\otimes I_n$ is positive definite.
\end{lemma}
\begin{proof}
    The proof is given in \Cref{app:Hpsd}.
\end{proof}

\subsection{Main results}\label{subsec:mainresults}
Note that the convexity of $J_i$ in \Cref{Ass:problem} is not sufficient to establish the convergence of \Cref{Alg}. We therefore impose strong monotonicity and Lipschitz continuity on the pseudo-gradient mapping. Related assumptions are commonly
adopted in distributed equilibrium seeking; see, e.g.,
\cite{paccagnan2018nash,yi2019operator,yu2017distributed}.
%We next impose the following cocoercivity assumption on the pseudo-gradient mapping $F$, which has also been adopted in \cite{salehisadaghiani2017distributed, franci2020distributed,franci2020distributed2}. In comparison, in distributed GNEPs, often stronger assumptions, for example, the strong monotonicity and Lipschitz continuity of $F$, are required \cite{paccagnan2018nash,yi2019operator,yu2017distributed}.  Note that such an assumption is not restrictive in practical setting. In particular, it is satisfied whenever each cost function $J_i$ is convex and $\nabla_i J_i$ is Lipschitz continuous.
\begin{assumption}\label{Ass:monotonicity} The pseudo-gradient $F$ in \Cref{Def:GNE} is $\rho$-strongly monotone and
$L_F$-Lipschitz continuous on $\mathbb R^n$, i.e., there exist $\rho>0$ and $L_F>0$ such that
\begin{equation*}
\begin{aligned}
\langle F(x)-F(y),\,x-y\rangle &\ge \rho\|x-y\|^2\\
\|F(x)-F(y)\|&\le L_F\|x-y\| \qquad \forall\, x,y\in\mathbb R^n .
\end{aligned}
\end{equation*}
\end{assumption}
Based on \Cref{Ass:monotonicity}, we obtain the following analogous properties of the extended pseudo-gradient mapping.
\begin{remark}
Define the extended pseudo-gradient
$\boldsymbol F(\underline x):=\operatorname{col}\big(\nabla_i J_i(x^i)\big)_{i\in V}$ for
$\underline x=\operatorname{col}(x^i)_{i\in V}\in\mathbb R^{nN}${;} then
$\boldsymbol F(\mathbf 1_N\otimes x)=F(x)$. Thus{,} \Cref{Ass:monotonicity} implies that
\begin{equation}\label{Eq:strongmonotone}
\begin{aligned}
    &\langle \boldsymbol F(\mathbf 1_N\otimes x)-\boldsymbol F(\mathbf 1_N\otimes y), x-y \rangle\\
    &\quad\geq \rho \|x-y\|^2 \qquad \forall x,y\in \mathbb R^n.
\end{aligned}
\end{equation}
Moreover,
since $\nabla_i J_i(x)-\nabla_i J_i(y)$ is the $i$-th block of
$F(x)-F(y)$, \Cref{Ass:monotonicity} implies
\[
\begin{aligned}
\|\boldsymbol F(\underline x)-\boldsymbol F(\underline y)\|^2
&=\sum_{i\in V}\|\nabla_i J_i(x^i)-\nabla_i J_i(y^i)\|^2\\
&\le L_F^2\,\|\underline x-\underline y\|^2
\end{aligned}
\]
for all $\underline x,\underline y\in\mathbb R^{nN}$, i.e.,
\begin{equation}\label{Eq:Lip}
    \|\boldsymbol F(\underline x)-\boldsymbol F(\underline y)\| \leq L_F\|\underline x-\underline y\| \quad \forall \underline x,\underline y\in\mathbb R^{nN}.
\end{equation}
\end{remark}

We are now ready to state the main convergence result of \Cref{Alg}.
\begin{theorem}\label{Thm:conv}
    Suppose that Assumptions~\ref{Ass:problem}--\ref{Ass:monotonicity} hold. Let $\{x^i(k)\}_{i\in V}$ be a sequence generated by \Cref{Alg}. If the parameters satisfy
     \begin{equation}\label{Eq:parameters} 
     \begin{aligned}
        & \theta\in (0,2), \quad (2-\gamma)\lambda_{\min}(H) > \frac{3L_F^2}{2\rho}, \\
         & (2-\gamma)\rho\lambda_2(L)c>3N\big(L_F^2+c^2\|B\|^4\big),
         \end{aligned}
     \end{equation}
   % where $L_F$ and $\rho$ are defined in \Cref{Ass:monotonicity}, $L:=D-A$ is the Laplacian matrix of the graph $G(V, \mathcal E)$ and $\lambda_2(L)$ is its algebraic connectivity,
   then the sequence $\{x^i(k)\}_{i\in V}$ converges to the variational equilibrium of \eqref{Eq:P}.
\end{theorem}
\begin{proof}
  By \Cref{Ass:problem}, there exists a v-KKT pair $(x^{*}, \lambda^*)$ of \eqref{Eq:P} satisfying
  \begin{equation}\label{Eq:opt}
      \begin{aligned}
          &0\in \nabla_i J_i(x^{*}) + B_i^T \lambda^{*}+\mathcal N_{\Omega_i}(x_i^{*}) \quad \forall i\in V\\
          & \ B x^{*} = b.
      \end{aligned}
  \end{equation}
Recall $w^i$ from \eqref{Eq:wdef}. By Step \ref{Item:multiplierupdate}, one has
  \begin{equation}\label{Eq:w}
      w^i(k) = w^i(k-1)+c \gamma \sum_{j\in N_i} \big(y^i(k-1)- y^j(k-1)\big)
  \end{equation}
  for all $k\in \mathbb N$.
  By \eqref{Eq:y_i}, Step \ref{Item:lambda}, and the convexity of $\Omega_i$, the following holds for all $x^i_i\in \Omega_i$:
  \begin{equation}\label{Eq:opty_i}
  \begin{aligned}
    &\Big< \nabla_i J_i(x^i(k-1))+B_i^T\lambda(k)\\
    &\quad+cB_i^TB(y^i(k)-y(k))+w_i^i(k)\\
    &\quad+c(1-\theta)B_i^T(By(k)-b)+\beta_i(y^i_i(k)-x^i_i(k-1))\\
    &\quad+2c\sum_{j\in N_i} \Big( y_i^i(k)-
       \frac{x_i^i(k-1)+x_i^j(k-1)}{2} \Big),\\
    &\quad x^i_i- y_i^i(k) \Big> \geq 0
      \end{aligned}
  \end{equation}
  By \eqref{Eq:y_-i}, one has
  \begin{equation}
  \begin{aligned}
     &\Big< 2c \sum_{j\in N_i} \Big( y_{-i}^i(k)-\frac{x^i_{-i}(k-1)+x^j_{-i}(k-1)}{2} \Big)\\
      &\quad+w^i_{-i}(k),\ x^i_{-i}-y^i_{-i}(k) \Big> \geq 0 \quad \forall x^i_{-i}\in \Omega_{-i},
      \end{aligned}
  \end{equation}
  which, together with \eqref{Eq:w} and \eqref{Eq:opty_i}, implies
  % for checking
  %\begin{equation*}
  %    \begin{aligned}
  %       & \Big< \nabla_i J_i(x^i(k-1))+B_i^T\lambda^i(k-1)+\beta_i(y^i_i(k)-x^i_i(k-1)),\\
  %       &x_i^i-y_i^i(k)\Big >+
  %        \Big< w^i(k)+ 2c \sum_{j\in N_i} y^i(k)-\frac{x^i(k-1)+x^j(k-1)}{2},\\
  %        &
  %        x-y^i(k) \Big>
   %        \geq 0 \quad \forall x\in \Omega.
  %    \end{aligned}
  %\end{equation*}
 % By \eqref{Eq:wdef}, we have
   \begin{equation}\label{Eq:1}
      \begin{aligned}
         & \Big< \nabla_i J_i(x^i(k-1))+B_i^T\lambda(k)\\
         &\quad+ \beta_i(y^i_i(k)-x^i_i(k-1))+cB_i^TB(y^i(k)-y(k))\\
         &\quad+c(1-\theta)B_i^T(By(k)-b),\
          x_i^i-y_i^i(k)\Big > \\
          & + \Big< w^i(k+1)+ c(1-\gamma)\sum_{j\in N_i} \left(y^i(k)-y^j(k)\right)\\
          &\quad+c \sum_{j\in N_i} \Big(
          {y^i(k)+y^j(k)}\\
          &\qquad\qquad-(x^i(k-1)+x^j(k-1))\Big),\\
         &\quad x^i-y^i(k) \Big> \geq 0 \qquad \forall x^i\in \Omega.
      \end{aligned}
  \end{equation}
  Recall \eqref{Eq:notation_vector_conv} and \eqref{Eq:matrices_conv}, and set $b_N:=\mathbf{1}_N\otimes b$. Summing \eqref{Eq:1} over $i\in V$ yields
  \begin{equation}\label{Eq:1+1}
   \begin{aligned}
   &  \big< \boldsymbol F(\underline{x}(k-1))+ \underline B^T \underline \lambda(k) + M (y(k)-x(k-1))\\
   &\quad + c(1-\theta) \underline B^T (B_N y_N(k)-b_N)\\
   &\quad+c\underline B^TB_N(\underline y(k)- y_N(k)),\ x
   -y(k) \big>\\
   &+\big< \underline w (k+1)+ c \bar Q (\underline y(k)-\underline x(k-1))\\
    &\quad+ c(1-\gamma)\bar L \underline y(k),\ \underline x - \underline y(k) \big> \geq 0,
     \end{aligned}
  \end{equation}  
  where $\bar Q$ is defined in \Cref{Lem:Hpsd}. 
  
  Now take $x^i=x^*$ for all $i\in V$ in \eqref{Eq:1+1}, i.e., $\underline x = \underline x^*:=\mathbf 1_N\otimes x^* \in \mathbb R^{Nn}$, and set $ \underline \lambda^* := \textbf{1}_N \otimes \lambda^*$. Since $y_i^i(k)\in\Omega_i$, the first relation in \eqref{Eq:opt} yields
  \begin{equation}\label{Eq:sumopt}
      \left< \boldsymbol F(\underline x^*)+ \underline B^T \underline \lambda^*, y(k)-x^* \right> \geq 0.
  \end{equation}
  Let $u^{ij*}=v^{ij*}:=0$ for all $i\in V$, $j\in N_i$, so that $\underline w^*=0$.
  Then, \eqref{Eq:1+1}, \eqref{Eq:sumopt}, and the second relation in \eqref{Eq:opt} imply
    \begin{equation}\label{Eq:2}
   \begin{aligned}
   &  \big< \boldsymbol F(\underline{x}(k-1))-\boldsymbol F(\underline x^*)+\underline B^T (\underline \lambda (k)- \underline \lambda^*), x^*-y(k) \big>\\
   &+ \big< M (y(k)-x(k-1))+ c \underline B^T B_N(\underline y(k)-y_N(k))\\
   &+ c(1-\theta) \underline B^T (B_N y_N(k)-b_N) , x^*-y(k) \big>\\
   &+
  \big< \underline w (k+1)-\underline w^* + 
    c \bar Q(\underline y(k)-\underline x(k-1))\\
    &+c(1-\gamma)\bar L \underline y(k), \underline x^* - \underline y(k) \big> \geq 0.
     \end{aligned}
  \end{equation}
Since
\begin{equation*}
\begin{aligned}
  &  \big< M (y(k)-x(k-1)),  x^*-y(k) \big>\\
  &= \big< \bar G (\underline y(k)-\underline x(k-1)), \underline x^*-\underline y(k) \big>,
    \end{aligned}
\end{equation*}
\eqref{Eq:2} becomes
\begin{equation}\label{Eq:4}
     \begin{aligned}
  0 \leq  &\underbrace{\big<\boldsymbol F(\underline{x}(k-1))-\boldsymbol F(\underline x^*), x^*-y(k)\big>}_{T_F} \\
  &+\underbrace{\big< \underline B^T (\underline \lambda (k)-\underline \lambda^*), x^*-y(k)\big> }_{T_{\lambda}} \\
& +\underbrace{\begin{aligned}[t]&c\big< B_N(\underline y(k)-y_N(k))\\
   &\quad+(1-\theta) (B_Ny_N(k)-b_N),\ \underline B(x^*-y(k)) \big>\\
   &+\big<c(1-\gamma)\bar L \underline y(k), \underline x^* - \underline y(k) \big>\end{aligned}}_{T_y}\\
   &+ \underbrace{\big< \underline w(k+1)-\underline w^*, \underline x^* - \underline y(k) \big>}_{T_w} \\
   &+\underbrace{\big<H(\underline y(k)-\underline x(k-1)), \underline x^* - \underline y(k) \big>}_{T_H}.
     \end{aligned}
\end{equation}

\noindent\textbullet~$T_F$: By \Cref{Ass:monotonicity}, \Cref{Lem:graph} \ref{Item:b}, \eqref{Eq:strongmonotone}, \eqref{Eq:Lip}, and \eqref{Eq:Young} with $\varepsilon := \frac{2}{3}\rho $, we have
\begin{equation}\label{Eq:F}
\begin{aligned}
    T_F&= \big<\boldsymbol F(\underline{x}(k-1))-\boldsymbol F(\underline y(k)), x^*-y(k) \big> \\
    &\quad+ \big< \boldsymbol F(\underline y(k))-\boldsymbol F (\mathbf 1_N \otimes y(k)), x^*-y(k) \big>\\
    &\quad+ \big< \boldsymbol F(\mathbf 1_N \otimes y(k))-\boldsymbol F (\mathbf 1_N \otimes x^*), x^*-y(k) \big>\\
    &\leq  \frac{3L_F^2}{4\rho} \|\underline{x}(k-1)-\underline y(k)\|^2 + \frac{\rho}{3} \|x^*-y(k)\|^2 \\
    &\quad + \frac{3L_F^2\|\underline y(k)-\mathbf 1_N \otimes y(k)\|^2}{4\rho} + \frac{\rho}{3} \|x^*-y(k)\|^2\\
    &\quad -\rho \|x^*-y(k)\|^2 \\
    &\leq  \frac{3L_F^2}{4\rho} \|\underline{x}(k-1)-\underline y(k)\|^2\\
    &\quad + \frac{3L_F^2N}{2 \lambda_2(L)\rho} E_k - \frac{\rho}{3} \|x^*-y(k)\|^2.
     \end{aligned}
\end{equation}

\noindent\textbullet~$T_{\lambda}$: By the second relation in \eqref{Eq:opt} and \eqref{Eq:3pt}, we have
\begin{equation}\label{Eq:lambda}
    \begin{aligned}
      T_{\lambda}&= \big< \underline \lambda (k)-\underline \lambda^*, \underline B (x^*-y(k))\big>\\
       &=  \big<\lambda (k)-\lambda^*, b- By(k) \big>\\
       &=\frac{1}{c\theta} \big<\lambda (k)-\lambda^*, \lambda(k-1)-\lambda(k) \big>\\
       &= \frac{1}{2c\theta}\big(\| \lambda(k-1)-  \lambda^*\|^2-\| \lambda(k) -\lambda^*\|^2\\
       &\qquad - \| \lambda(k) - \lambda(k-1)\|^2\big).
    \end{aligned}
\end{equation}

\noindent\textbullet~$T_{y}$: By \Cref{Lem:graph} and \eqref{Eq:Young} with $\varepsilon:=\frac{2}{3}\rho$, we have
\begin{equation}\label{Eq:y1}
    \begin{aligned}
        &c \big< \underline B^T B_N (\underline y(k)-y_N(k)), x^*-y(k)\big> \\
        & \leq \frac{c^2\|B\|^4}{2\varepsilon} \|\underline y(k)-y_N(k)\|^2 + \frac{\varepsilon}{2}\|x^*-y(k)\|^2\\
        & \leq \frac{3c^2N\|B\|^4}{2\rho \lambda_2(L)}E_k +\frac{\rho}{3}\|x^*-y(k)\|^2,
    \end{aligned}
\end{equation}
where we used $\|\underline B\|=\max_{i\in V} \|B_i\| \leq \|B\|$ and $\|B_N\|=\|B\|$.

By the second relation in \eqref{Eq:opt} again, we have
\begin{equation}\label{Eq:y2}
    \begin{aligned}
       & \big< c(1-\theta) (B_N y_N(k)-b_N ), \underline B(x^*-y(k))\big>\\
       &= c(1-\theta) \big< By(k)-b, \sum_{i=1}^N B_i (x^{*}_i -y^i_i(k)) \big>\\
       & = c(1-\theta) \big< By(k)-b, b-By(k) \big>\\
       & = c(\theta-1)\|By(k)-b\|^2\\
       & = - \frac{1-\theta}{c\theta^2}\| \lambda(k)-\lambda(k-1)\|^2.
    \end{aligned}
\end{equation}

Since $\bar L$ is symmetric and $\bar L \underline x^*=0$, we have
\begin{equation}\label{Eq:y3}
\begin{aligned}
    c(1-\gamma) \big< \bar L \underline y(k), \underline x^* -\underline y(k)\big>&=-c(1-\gamma)\underline y(k)^T{\bar L}\underline y(k)\\
    &= -c(1-\gamma) E_k,
    \end{aligned}
\end{equation}
where the last equality is due to \eqref{Eq:E}.

Therefore, \eqref{Eq:y1}, \eqref{Eq:y2}, and \eqref{Eq:y3} yield
\begin{equation}\label{Eq:y}
\begin{aligned}
    T_y &\leq \left(\frac{3c^2N\|B\|^4}{2\rho \lambda_2(L)}-c(1-\gamma)\right)E_k \\
    &\quad+\frac{\rho}{3}\|x^*-y(k)\|^2- \frac{1-\theta}{c\theta^2}\| \lambda(k)-\lambda(k-1)\|^2.
    \end{aligned}
\end{equation}

\noindent\textbullet~$T_{w}$: By \eqref{Eq:wdef}, we have
\begin{equation}\label{Eq:w1}
\begin{aligned}
    & T_w= \sum_{i\in V} \sum_{j\in N_i} \big< u^{ij}(k+1)+ v^{ji}(k+1)\\
    &\qquad\qquad-u^{ij*}-v^{ji*},\ x^*-y^i(k) \big>\\
    % for checking
   % & = \sum_{i\in V} \sum_{j\in N_i} \big< u^{ij}(k+1)-u^{ij*},x^*-y^i(k) \big> \\
  %  & ~~~~ + \sum_{i\in V} \sum_{j\in N_i} \big< v^{ij}(k+1)-v^{ij*},x^*-y^j(k) \big>\\
    & = \sum_{i\in V} \sum_{j\in N_i} \big< u^{ij}(k+1)-u^{ij*},x^*-y^i(k) \big> \\
    &\quad + \sum_{i\in V} \sum_{j\in N_i} \big< -u^{ij}(k+1)+u^{ij*}, x^*-y^j(k) \big>\\
    & =  \sum_{i\in V} \sum_{j\in N_i}\big< u^{ij}(k+1)-u^{ij*},y^j(k)- y^i(k)\big>\\
    & =  \frac{2}{c\gamma} \sum_{i\in V} \sum_{j\in N_i}\big< u^{ij}(k+1)-u^{ij*}, u^{ij}(k)-u^{ij}(k+1)\big>\\
    & = \frac{1}{c\gamma} \Big( \|\underline u(k)-\underline u^*\|^2-\|\underline u(k+1)-\underline u^*\|^2\\
    &\qquad - \|\underline u (k+1)-\underline u(k)\|^2\Big),
    \end{aligned}
\end{equation}
where $\underline u(k):=\text{col}(u^i(k))_{i\in V}$ with $u^i(k)=\text{col}(u^{ij}(k))_{j\in N_i}$ and $\underline u^* = \text{col}(u^{i*})_{i\in V}$ with $u^{i*}=\text{col}(u^{ij*})_{j\in N_i}$. Here, the second equality uses the symmetry of the undirected graph to reindex the
terms involving $v^{ji}$ together with \eqref{Eq:adduv=0},
the penultimate equality follows from Step
\ref{Item:multiplierupdate}, and the last one from \eqref{Eq:3pt}.

Meanwhile, Step \ref{Item:multiplierupdate} and \eqref{Eq:E} imply 
\begin{equation*}
\begin{aligned}
   & \| \underline u(k+1) - \underline u(k)\|^2 = \sum_{i\in V} \sum_{j\in N_i}\| u^{ij}(k+1)-u^{ij}(k)\|^2 \\
   & = \sum_{i\in V} \sum_{j\in N_i} \| \frac{c\gamma}{2} (y^i(k)-y^j(k))\|^2 = \frac{c^2\gamma^2}{2} E_k.
    \end{aligned}
\end{equation*}
Thus, \eqref{Eq:w1} becomes
\begin{equation}\label{Eq:optw}
\begin{aligned}
    T_w&= \frac{1}{c\gamma} \|\underline u(k)-\underline u^*\|^2-\frac{1}{c\gamma} \|\underline u(k+1)-\underline u^*\|^2\\
    &\quad - \frac{c\gamma}{2}E_k.
    \end{aligned}
\end{equation}
\noindent\textbullet~$T_{H}$: By Step \ref{Item:explolation}, we have
\begin{equation}\label{Eq:x_y}
\begin{aligned}
\|\underline x(k)-\underline x^*\|_H^2
&=\gamma\|\underline y(k)-\underline x^*\|_H^2\\
&\quad +(1-\gamma)\|\underline x(k-1)-\underline x^*\|_H^2\\
&\quad-\gamma(1-\gamma)
\|\underline y(k)-\underline x(k-1)\|_H^2.
\end{aligned}
\end{equation}
By \eqref{Eq:3pt} and \eqref{Eq:x_y}, we have 
\begin{equation}\label{Eq:H}
\begin{aligned}
&T_H
=
\frac{1}{2\gamma}
\|\underline x(k-1)-\underline x^*\|_H^2
-\frac{1}{2\gamma}
\|\underline x(k)-\underline x^*\|_H^2\\
&-\frac{2-\gamma}{2}
\|\underline y(k)-\underline x(k-1)\|_H^2.
\end{aligned}
\end{equation}

Define
\begin{equation}\label{Eq:phi}
\begin{aligned}
    \phi_k:={}&\frac{1}{2\gamma} \|\underline x(k) - \underline x^* \|_H^2 + \frac{1}{c\gamma}\|\underline u (k+1)- \underline u^*\|^2\\
    &+ \frac{1}{2c\theta}\| \lambda (k)- \lambda^*\|^2.
\end{aligned}
\end{equation}
Then, by \eqref{Eq:4}, \eqref{Eq:F}, \eqref{Eq:lambda}, \eqref{Eq:y}, \eqref{Eq:optw}, and \eqref{Eq:H}, one has 
\begin{equation}\label{Eq:phi_dec}
\begin{aligned}
    & \phi_k\leq \phi_{k-1}- \frac{2-\theta}{2c\theta^2} \|\lambda(k)-\lambda(k-1)\|^2\\
    &- \frac{1}{2} \tau_1\|\underline x(k-1) - \underline y(k) \|^2 - \frac{1}{2}\tau_2 E_k
    \end{aligned}
\end{equation}
with
\begin{equation*}
\begin{aligned}
\tau_1&:=(2-\gamma) \lambda_{\min}(H) - \frac{3L_F^2}{2\rho},\\
\tau_2&:=(2-\gamma)c-\frac{3N(L_F^2+c^2\|B\|^4)}{\rho \lambda_2(L)}.
\end{aligned}
\end{equation*}
By \eqref{Eq:parameters}, we have $\tau_1 > 0$, $\tau_2>0$, and $\frac{2-\theta}{2c\theta^2}>0$. Thus, the above inequality implies that
\begin{equation}\label{Eq:asymptotic}
\begin{aligned}
&\underline x(k-1)-\underline y(k)\to0,\quad \lambda(k)- \lambda(k-1)\to0,\\
& y^i(k)-y^j(k)\to0 \quad \forall i,j\in V,
\end{aligned}
\end{equation}
and
$\{\underline x(k)\}$, $\{\underline u(k)\}$, and
$\{\lambda(k)\}$ are bounded. Thus, $\{x^i(k)\}$ and $\{u^{ij}(k)\}$ are also bounded. Hence, there exists a common subsequence
$\{k_\ell\}$ such that
\begin{equation}\label{Eq:limits}
   x^i(k_\ell)\to\bar x^{i*}, \quad u^{ij}(k_\ell) \to \bar u ^{ij*}, \quad \lambda(k_\ell)\to \bar \lambda^* 
\end{equation}
where $\bar x^{i*}$, $\bar u^{ij*}$, and $\bar \lambda^*$ are the corresponding limits. By \eqref{Eq:adduv=0}, the subsequence $\{v^{ij}(k_\ell)\}$ is also convergent; we denote its limit by $\bar v^{ij*}$.  It remains to verify that $\bar x^{i*}$ is a variational equilibrium of \eqref{Eq:P} for each $i\in V$.

By \eqref{Eq:limits} and Step \ref{Item:explolation}, we have
\begin{equation*}
    x^i(k_\ell-1) \to \bar x^{i*}, \quad  y^i(k_\ell)\to \bar x^{i*} \quad \forall i\in V.
 \end{equation*}
Since $y^i(k)-y^j(k)\to 0${,} we have
\begin{equation}\label{Eq:xi=j}
    \bar x^{i*} =\bar x^{j*}:=\bar x^* \quad \forall i,j\in V.
    \end{equation}
 Then, by Step \ref{Item:lambda} and $\lambda(k)- \lambda(k-1)\to0$ in \eqref{Eq:asymptotic}, we have
 \begin{equation}\label{Eq:com_const}
     B \bar x^{*}=b.
 \end{equation}
 Moreover, \eqref{Eq:adduv=0} implies
 \begin{equation}\label{Eq:optuv=0}
     \bar u^{ij*}+\bar v^{ij*}=0 \quad \forall j\in N_i, i\in V.
 \end{equation}
Passing to the limit along $\{k_\ell\}$ in the optimality condition of \eqref{Eq:y_i} and using \eqref{Eq:asymptotic}, \eqref{Eq:xi=j}, and \eqref{Eq:com_const}, we obtain
\begin{equation}\label{KKTconsensus}
\begin{aligned}
0\in{}& \nabla_i J_i (\bar x^{*})+ B_i^T\bar \lambda^{*}+\mathcal N_{\Omega_i}(\bar x_i^{*})\\
&+ \sum_{j\in N_i} \left(\bar u^{ij*}_i +\bar v ^{ji*}_i\right) \qquad \forall i\in V.
\end{aligned}
\end{equation}
In view of \eqref{Eq:xi=j}, \eqref{Eq:com_const}, \eqref{Eq:optuv=0}, and \eqref{KKTconsensus}, $\bar x^{*}$ is a KKT point of \eqref{Eq:consensusGNEP}.

By \Cref{Lem:sumw}, for any $i\in V$ and $k\in\mathbb N$, we have $0=\sum_{s\in V} w^s_i(k) = w^i_i(k) + \sum_{s\neq i} w_i^s(k)$. Let $\bar w^{i*}:= \sum_{j\in N_i} (\bar u^{ij*}+ \bar v^{ji*})$ denote the limit of $w^i(k_\ell)$. Passing to the limit in \eqref{Eq:y_-i} yields $\bar w^{i*}_{-i} = 0$, i.e., $\bar w_{i}^{s*}= 0$ for all $i\in V$ and $s\neq i$. Hence, $\bar w_i^{i*}=0$, and \eqref{KKTconsensus} becomes
\begin{equation*}
    0\in \nabla_i J_i (\bar x^{*})+ B_i^T\bar \lambda^{*}+\mathcal N_{\Omega_i}(\bar x_i^{*}),
\end{equation*}
which, together with \eqref{Eq:com_const}, implies that $(\bar x^*, \bar \lambda^*)$ is a variational KKT pair of \eqref{Eq:P}. Hence, $\bar x^*$ is a variational equilibrium of \eqref{Eq:P}.

By \Cref{Ass:monotonicity}, the variational equilibrium of
\eqref{Eq:P} is unique{;} hence, $\bar x^* = x^*$. Since $\{x^i(k)\}$ is bounded and the above argument applies to every convergent subsequence, every
accumulation point of $\{x^i(k)\}$ equals $x^*$. Therefore, the entire sequence
$\{x^i(k)\}$ converges to the v-GNE $x^*$ for every $i\in V$.
\end{proof}

\begin{remark}\label{Rem:parameters}
Condition~\eqref{Eq:parameters} is sufficient for the convergence result, but it is conservative. The second inequality in~\eqref{Eq:parameters} can be satisfied by
rescaling $(B,b)\mapsto(sB,sb)$ with  $s>0,$ which is sufficiently small. Moreover, $H\succeq\min\{c,\min_{i\in V}\beta_i\}H_1$, where $H_1$ denotes $H$ with $c=1$ and $\beta_i=1$ for all $i\in V$. %, which is positive definite by \Cref{Lem:Hpsd}. 
Hence, both inequalities in~\eqref{Eq:parameters} hold if $c$ and all $\beta_i$ are chosen large enough and, given $c$, $s$ is chosen small enough. % Nevertheless, \eqref{Eq:parameters} is restrictive: since $\lambda_2(L)\le N$ and $\rho\le L_F$, it requires $(2-\gamma)c>3L_F^2/\rho\ge3\rho$. 
The parameters in \Cref{Set:Num} are therefore chosen heuristically.
\end{remark}

We next establish a worst-case $\mathcal O(1/k)$ rate, analogous to that of the ADMM-type methods in \cite{he2015non}, in the non-ergodic sense that $\min_{1\leq j\leq k}\|\underline x(j)-\underline x(j-1)\|^2=\mathcal O(1/k)$.

\begin{theorem}\label{Thm:rate}
   Suppose that Assumptions~\ref{Ass:problem}--\ref{Ass:monotonicity} hold. If the parameters satisfy \eqref{Eq:parameters}, then for every $K\geq 1$,
   \begin{equation*}
       \min_{1\leq k\leq K} \|\underline x (k) -\underline x(k-1)\| \leq \left(\frac{C\phi_0}{K}\right)^{\frac{1}{2}},
   \end{equation*}
   where $\phi_0$ is defined in \eqref{Eq:phi} and
   \begin{equation*}
       C:=\frac{2\gamma^2}{(2-\gamma)\lambda_{\min}(H)-\frac{3L_F^2}{2\rho}}.
   \end{equation*}
\end{theorem}
\begin{proof}
  %  Let us denote
  %  \begin{equation*}
   %     R_k:= \| \lambda(k)-\lambda(k-1)\|^2+ \|\underline x(k-1)-\underline y(k)\|^2 + E_k \quad \forall k\in \mathbb N.
   % \end{equation*}
    By \eqref{Eq:phi_dec} and Step \ref{Item:explolation}, we have
    \begin{equation*}
        \frac{\tau_1}{2\gamma^2} \|\underline x (k) -\underline x(k-1)\|^2 \leq \phi_{k-1}-\phi_k \quad \forall k\in \mathbb N.
    \end{equation*}
    Then for every $K\geq 1$, 
    \begin{equation*}
        \frac{\tau_1}{2\gamma^2} \sum_{1\leq k \leq K} \|\underline x (k) -\underline x(k-1)\|^2 \leq \phi_0.
    \end{equation*}
   Consequently,
    \begin{equation*}
        \min_{1\leq k\leq K} \|\underline x (k) -\underline x(k-1)\|^2 \leq \frac{2\gamma^2}{K\tau_1} \phi_0,
    \end{equation*}
    i.e.,
    \begin{equation}\label{Eq:rate}
        \min_{1\leq k\leq K} \|\underline x (k) -\underline x(k-1)\| \leq \left( \frac{2\gamma^2}{K\tau_1} \phi_0 \right)^{\frac{1}{2}}.
    \end{equation}
    This completes the proof.
\end{proof}

We next analyze the iteration complexity of \Cref{Alg}.
\begin{corollary}\label{Cor:terminates}
     Suppose that Assumptions~\ref{Ass:problem}--\ref{Ass:monotonicity} hold. If the parameters satisfy \eqref{Eq:parameters}, then \Cref{Alg} terminates after at most
     \begin{equation*}
         K_{\mathrm{\epsilon}}:= \left\lceil \frac{\eta_1\eta_2\phi_0}{\mathrm{\epsilon}^2}\right\rceil
     \end{equation*}
     iterations, where
     \begin{equation*}
         \eta_1:=\max\left\{1, \frac{1}{c^2\theta^2}\right\}, \quad \eta_2:=\max \left\{\frac{2c\theta^2}{2-\theta}, \frac{2}{\tau_1}, \frac{2}{\tau_2} \right\}
     \end{equation*}
     with $\tau_1 $ and $\tau_2$ as in the proof of \Cref{Thm:conv}.
\end{corollary}
\begin{proof}
    The proof is given in \Cref{app:terminates}.
\end{proof}

%\begin{remark}\label{Rem:parameter_selection}
%The parameters in \ref{Item2}-\ref{Eq:paras} can be selected sequentially.
%First, choose $\gamma\in [1,2)$. Then choose a moderate value of $c$, since an excessively
%large $c$ increases the quadratic term
%$
%\frac{c^2}{\rho}
%\sum_{i<j}\left\|B_i^\top B_j\right\|_{\mathrm F}^2.$
%Finally, increase the proximal parameters $\beta_i$ to improve
%$\lambda_{\min}(H)$ and check \ref{Eq:paras}. If the condition is not satisfied, one may
%decrease $\gamma$, adjust $c$, or increase $\beta_i$.
%\end{remark}

\section{Numerical Results}\label{Set:Num}
This section presents numerical experiments on a generic multi-robot
placement problem and on a networked Cournot game to
illustrate the effectiveness of RIC-ADMM.
As noted in \cite[\S3.4.3]{boyd2011distributed},
an over-relaxation parameter in $[1.5,1.8]$
can improve the convergence of ADMM.
Following this empirical guideline, we use $\gamma=1.6$ combined with $\theta=0.4$ (damping) or $\theta=1.6$ (extrapolation)
in both experiments, and compare these variants with $\gamma=\theta=1$ (the non-relaxed IC-ADMM) and with the forward-backward method (FB) of \cite[Algorithm~3]{yin2026fully}. These parameter values, as well as $c=1/6$ below, are chosen heuristically and do not satisfy the sufficient condition~\eqref{Eq:parameters}; cf.\ \Cref{Rem:parameters}. RIC-ADMM is terminated once $r_k \leq 10^{-5}$, and FB once
\begin{equation*}
\max\Big\{\max_{i\in V}\|x_i(k)-x_i(k-1)\|,\ \|Bx(k)-b\|\Big\}\leq 10^{-5}.
\end{equation*}
In both experiments, the reference solution $x^*$ is the v-GNE computed by a primal-dual active set method \cite{hintermuller2002primal} applied to the associated KKT system.

\subsection{Multi-robot placement}\label{sub:robot}
We consider a generic multi-robot placement problem; see also \cite{yin2026fully}. The robots are partitioned into teams, and each team is assigned a shared task, e.g., a monitoring or inspection task, which is described by a task center. Each robot is required to operate close to its anchor point while coordinating with its neighbors, and the positions of each team have to be centered at its task center. Our goal is to determine the robots' equilibrium service locations.

Let \(x_i\in\mathbb{R}^2\) denote the service location of robot \(i\),
\(A_i\in\mathbb{R}^2\) be its anchor point, and let \(\delta_i>0\)
specify its admissible operating range.
For each task \(m\in\mathcal{M}\), let
\(\mathcal{R}_m\) be the set of robots assigned to it and
\(c_m\in\mathbb{R}^2\) its task center. To determine an equilibrium deployment, each robot $i$ solves the following optimization problem
\begin{equation*}
\begin{aligned}
\min_{x_i\in\mathbb{R}^2}\quad
& \frac{1}{2}\|x_i-A_i\|^2 + \frac{\kappa}{2} \sum_{j\in N_i} \|x_i-x_j\|^2\\
\text{s.t.}\quad
& x_i\in\Omega_i:=
\left\{
x\in\mathbb{R}^2
\ \middle|\
\|x-A_i\|_{\infty}\leq \delta_i
\right\},\\
& \frac{1}{|\mathcal{R}_m|}\sum_{j\in\mathcal{R}_m} x_j
= c_m,
\qquad \forall m\in\mathcal{M}.
\end{aligned}
\end{equation*}

\begin{figure}[t]
    \centering
    % trim removes the plot title, which repeats the caption
    \includegraphics[width=0.9\linewidth,trim=9 9 8 32,clip]{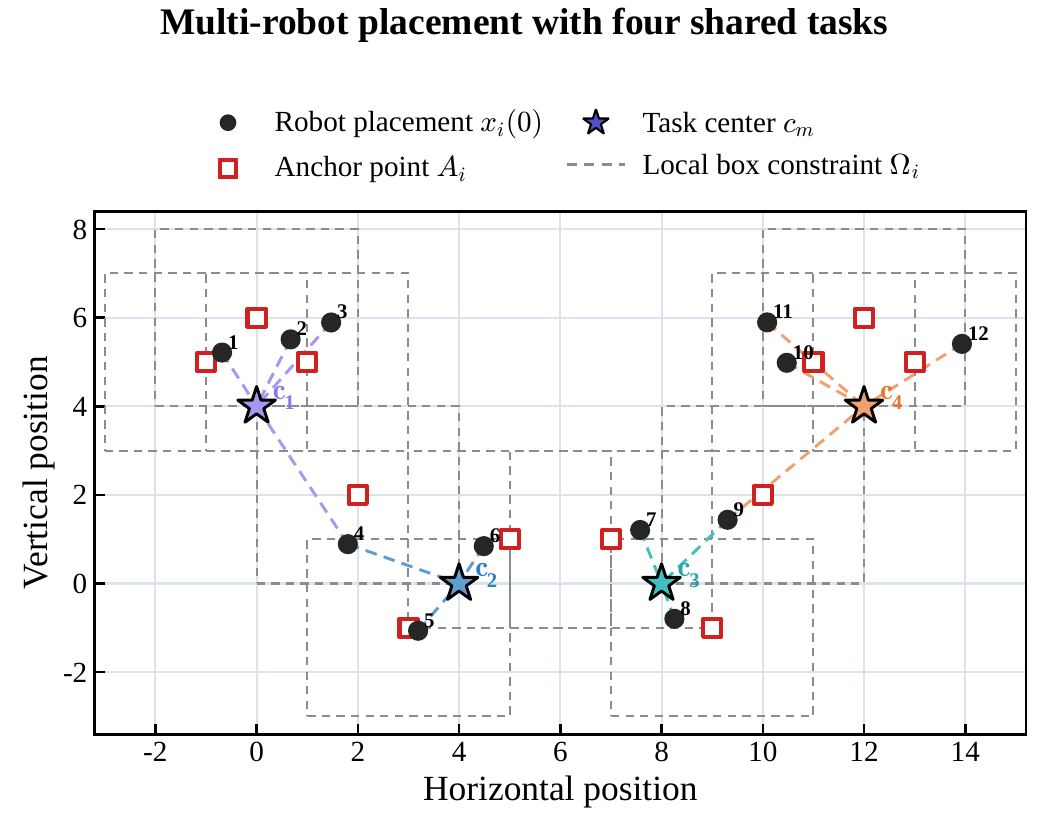}
    \caption{Multi-robot placement instance with 12 robots and four shared tasks.}
    \label{Fig:robot-placement}
\end{figure}

We consider an instance with four tasks and twelve robots, whose initial positions and admissible operating regions are illustrated in \Cref{Fig:robot-placement}. Robots~6 and~7 are additionally connected so that the communication graph is connected, as required by \Cref{Ass:connectedGraph}.

\begin{figure}[t]
    \centering
    % trim removes the empty margin around the plot
    \includegraphics[width=0.9\linewidth,trim=2 2 1 6,clip]{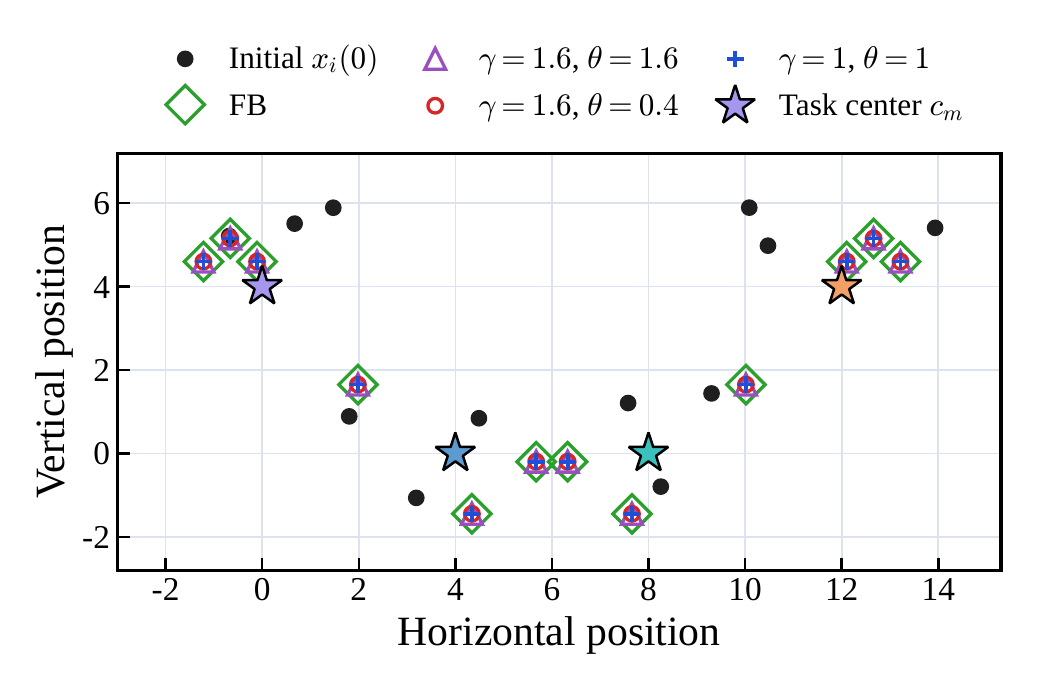}
    \caption{Final robot positions generated by RIC-ADMM and FB.}
    \label{Fig:finalpositions}
\end{figure}

We compare RIC-ADMM with $(\gamma,\theta)=(1,1)$, $(1.6,0.4)$, and $(1.6,1.6)$, and FB. For RIC-ADMM, we set $c=1/6$ and choose each proximal parameter $\beta_i$ as the Lipschitz constant of $\nabla_i J_i$ with respect to $x_i$, i.e., $\beta_i=1+\kappa|N_i|$ for all $i\in V$. All algorithms produce approximately the same final robot configuration; see \Cref{Fig:finalpositions}.

\begin{figure}[t]
\centering
% Generated figure (AIC-ADMM numerical results, stopping criterion r_k<=1e-5).
% Needs \usepackage{pgfplots}, \usetikzlibrary{calc}. Styles in plotstyle.tex.
\input{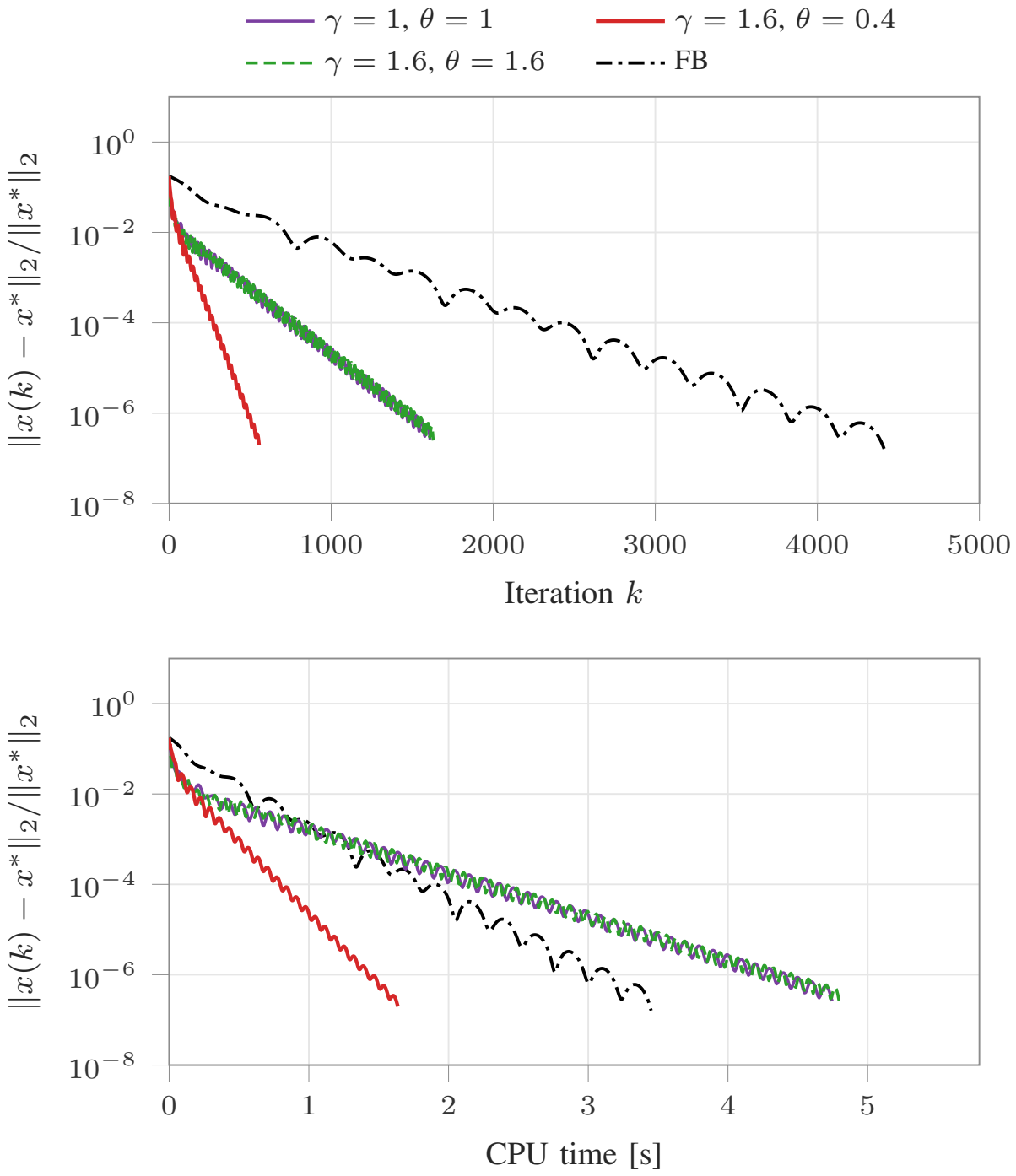}

\scalebox{0.9}{\begin{tikzpicture}
\begin{semilogyaxis}[nmaxis, name=nmI, xmin=0, xmax=5000, ymin=1e-8, ymax=1e1, ytick={1e-8,1e-6,1e-4,1e-2,1e0}, xlabel={Iteration $k$}, ylabel={$\|x(k)-x^*\|_2/\|x^*\|_2$}, nmlegend]
% legend in reading order; curves drawn FB first so the AIC-ADMM curves stay on top
\addlegendimage{nmA}\addlegendentry{$\gamma=1$, $\theta=1$}
\addlegendimage{nmB}\addlegendentry{$\gamma=1.6$, $\theta=0.4$}
\addlegendimage{nmC}\addlegendentry{$\gamma=1.6$, $\theta=1.6$}
\addlegendimage{nmF}\addlegendentry{FB}
\addplot[nmF, forget plot] table[x=k,y=rel]{robot/fb.dat};
\addplot[nmA, forget plot] table[x=k,y=rel]{robot/g1t1.dat};
\addplot[nmC, forget plot] table[x=k,y=rel]{robot/g1p6t1p6.dat};
\addplot[nmB, forget plot] table[x=k,y=rel]{robot/g1p6t0p4.dat};
\end{semilogyaxis}
\begin{scope}[yshift=-0.40\linewidth-1.35cm]
\begin{semilogyaxis}[nmaxis, name=nmT, xmin=0, xmax=5.8, ymin=1e-8, ymax=1e1, ytick={1e-8,1e-6,1e-4,1e-2,1e0}, xlabel={CPU time [s]}, ylabel={$\|x(k)-x^*\|_2/\|x^*\|_2$}]
\addplot[nmF] table[x=t,y=rel]{robot/fb.dat};
\addplot[nmA] table[x=t,y=rel]{robot/g1t1.dat};
\addplot[nmC] table[x=t,y=rel]{robot/g1p6t1p6.dat};
\addplot[nmB] table[x=t,y=rel]{robot/g1p6t0p4.dat};
\end{semilogyaxis}
\end{scope}
\end{tikzpicture}}
\caption{Relative error $\|x(k)-x^*\|_2/\|x^*\|_2$ versus the iteration $k$ (top) and the CPU time (bottom) for RIC-ADMM with different $(\gamma,\theta)$ and FB in the robot placement problem.}\label{Fig:robot_error}
\end{figure}

\Cref{Fig:robot_error} shows the relative error $\|x(k)-x^*\|_2/\|x^*\|_2$ versus the iteration $k$ and the CPU time. RIC-ADMM with $\gamma=1.6$ and $\theta=0.4$ satisfies the stopping criterion after 555 iterations and 1.64\,s, i.e., with 66\% fewer iterations and 65\% less CPU time than RIC-ADMM with $\gamma=\theta=1$ (1610 iterations, 4.75\,s), and with 87\% fewer iterations and 52\% less CPU time than FB (4412 iterations, 3.45\,s). When RIC-ADMM with $\gamma=1.6$ and $\theta=0.4$ terminates, the relative error of FB is still around $2.3\times10^{-2}$. In contrast, extrapolating the common multiplier with $\theta=1.6$ removes the acceleration, and RIC-ADMM then requires 1630 iterations and 4.80\,s, which is comparable to the non-relaxed version.

\begin{figure}[t]
\centering
% AIC-ADMM numerical results (stopping criterion r_k<=1e-5): top vs. iteration, bottom vs. CPU time.
% Needs \usepackage{pgfplots}, \usetikzlibrary{calc}. Styles in plotstyle.tex.
\input{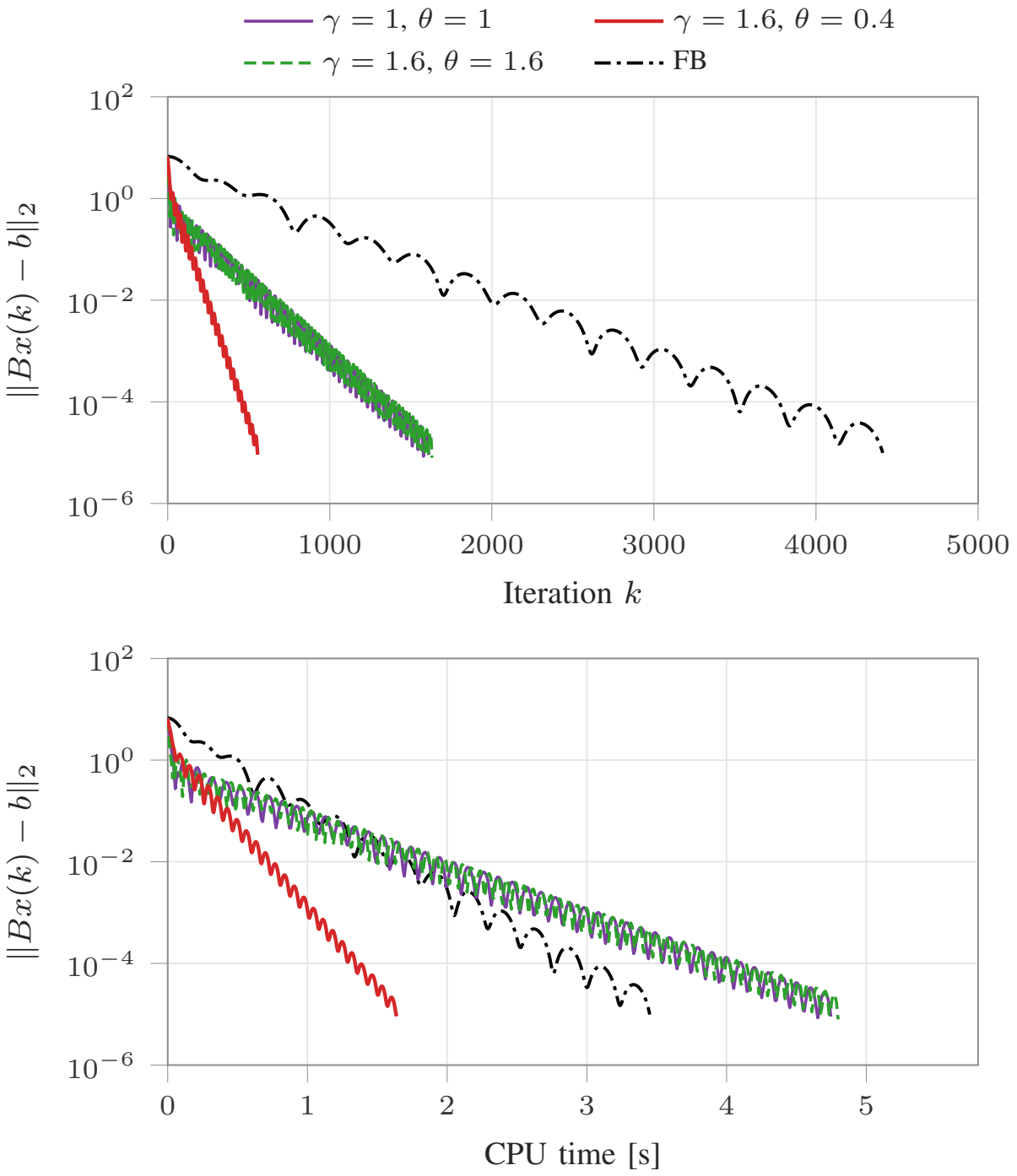}

\scalebox{0.9}{\begin{tikzpicture}
\begin{semilogyaxis}[nmaxis, name=nmI, xmin=0, xmax=5000, ymin=1e-6, ymax=1e2, ytick={1e-6,1e-4,1e-2,1e0,1e2}, xlabel={Iteration $k$}, ylabel={$\|Bx(k)-b\|_2$}, nmlegend]
% legend in reading order; curves drawn FB first so the AIC-ADMM curves stay on top
\addlegendimage{nmA}\addlegendentry{$\gamma=1$, $\theta=1$}
\addlegendimage{nmB}\addlegendentry{$\gamma=1.6$, $\theta=0.4$}
\addlegendimage{nmC}\addlegendentry{$\gamma=1.6$, $\theta=1.6$}
\addlegendimage{nmF}\addlegendentry{FB}
\addplot[nmF, forget plot] table[x=k,y=feas]{robot/fb.dat};
\addplot[nmA, forget plot] table[x=k,y=feas]{robot/g1t1.dat};
\addplot[nmC, forget plot] table[x=k,y=feas]{robot/g1p6t1p6.dat};
\addplot[nmB, forget plot] table[x=k,y=feas]{robot/g1p6t0p4.dat};
\end{semilogyaxis}
\begin{scope}[yshift=-0.40\linewidth-1.35cm]
\begin{semilogyaxis}[nmaxis, name=nmT, xmin=0, xmax=5.8, ymin=1e-6, ymax=1e2, ytick={1e-6,1e-4,1e-2,1e0,1e2}, xlabel={CPU time [s]}, ylabel={$\|Bx(k)-b\|_2$}]
\addplot[nmF] table[x=t,y=feas]{robot/fb.dat};
\addplot[nmA] table[x=t,y=feas]{robot/g1t1.dat};
\addplot[nmC] table[x=t,y=feas]{robot/g1p6t1p6.dat};
\addplot[nmB] table[x=t,y=feas]{robot/g1p6t0p4.dat};
\end{semilogyaxis}
\end{scope}
\end{tikzpicture}}
\caption{Feasibility residual $\|Bx(k)-b\|_2$ versus the iteration $k$ (top) and the CPU time (bottom) for RIC-ADMM with different $(\gamma,\theta)$ and FB in the robot placement problem.}\label{Fig:robot_feasibility}
\end{figure}

\Cref{Fig:robot_feasibility} shows the feasibility residual
\begin{equation*}
\|Bx(k)-b\|_2:=\Big(\sum_{m\in \mathcal{M}}\Big\|\sum_{j\in \mathcal{R}_m}x_j(k)-|\mathcal{R}_m|\,c_m\Big\|_2^2\Big)^{1/2}
\end{equation*}
of the shared constraints versus the iteration $k$ and the CPU time. It decreases in the same order as the relative error. At iteration 555, where RIC-ADMM with $\gamma=1.6$ and $\theta=0.4$ terminates with a residual of $9.1\times10^{-6}$, the residuals of RIC-ADMM with $\gamma=\theta=1$ and of FB are still around $2.4\times10^{-2}$ and $1.2$, respectively.

%\begin{figure}[t]
%    \centering
%    \includegraphics[width=0.9\linewidth]{Figues/Figure_3.png}
 %   \caption{Errors generated by RIC-ADMM with $\gamma=1$, $\gamma=1.6$, and FB.}\label{Fig:Numresults}
%\end{figure}

\subsection{Networked Cournot game}
Networked Cournot games provide a natural model for decentralized resource
allocation and competition over shared facilities, arising in a broad range of
practical settings, such as oligopolistic
markets, power markets, and
river-basin pollution control; see, e.g., \cite{bimpikis2019cournot, contreras2004numerical,krawczyk2000relaxation}. In these settings,
each agent pursues its individual economic objective, while its decision
simultaneously affects a common aggregate quantity and is subject to shared
system constraints.

We consider \(N\) companies and \(m\) markets. Company \(i\) chooses a vector
\(x_i\in\Omega_i\subseteq\mathbb{R}^{n_i}\), whose entries represent the
quantities delivered to the markets in which it operates. The matrix
\(B_i\in\mathbb{R}^{m\times n_i}\) specifies the corresponding company--market
connections. In particular, \(B_i x_i\) collects the supply of company \(i\) to
all markets. Meanwhile,
each market has a finite capacity, represented by
\[
    \sum_{i=1}^NB_ix_i= b,
\]
where \(b\in\mathbb{R}^m_{>0}\) is the vector of market capacities; this is the shared constraint in~\eqref{Eq:P} with $B=[B_1,\dots,B_N]$. 

%\coauthornote{\textbf{Equality capacity constraint.} A market capacity is usually an inequality $\sum_iB_ix_i\le b$ (as in \cite{yi2019operator}). Since RIC-ADMM handles equality constraints only, please state that the equality is a modeling choice (markets are cleared exactly at capacity) and mention it as a limitation, or reformulate with slack variables.}

The price of market $M_l$ is given by the linear inverse demand function
$p_l(x)=\bar P_l-d_l[Bx]_l$ with $\bar P_l>0$ and $d_l>0$. Denote
$\bar P:=\operatorname{col}(\bar P_1,\dots,\bar P_m)$ and $\Delta:=\operatorname{diag}(d_1,\dots,d_m)$, so that
$P(x)=\bar P-\Delta Bx$ is the vector of market prices and company $i$ earns $P(x)^T B_i x_i$.
The networked Cournot game is formulated as
\[
    \begin{aligned}
    \min_{x_i\in\Omega_i}\quad &
       \pi_i\sum_{j=1}^{n_i}[x_i]^2_j+q_i^T x_i-\big(\bar P-\Delta Bx\big)^T B_ix_i\\
    \text{s.t.}\quad &
         B_i x_i+\sum_{j\neq i}B_jx_j= b,
    \end{aligned}
\]
where $\pi_i>0$ and $q_i>0$ are constants.

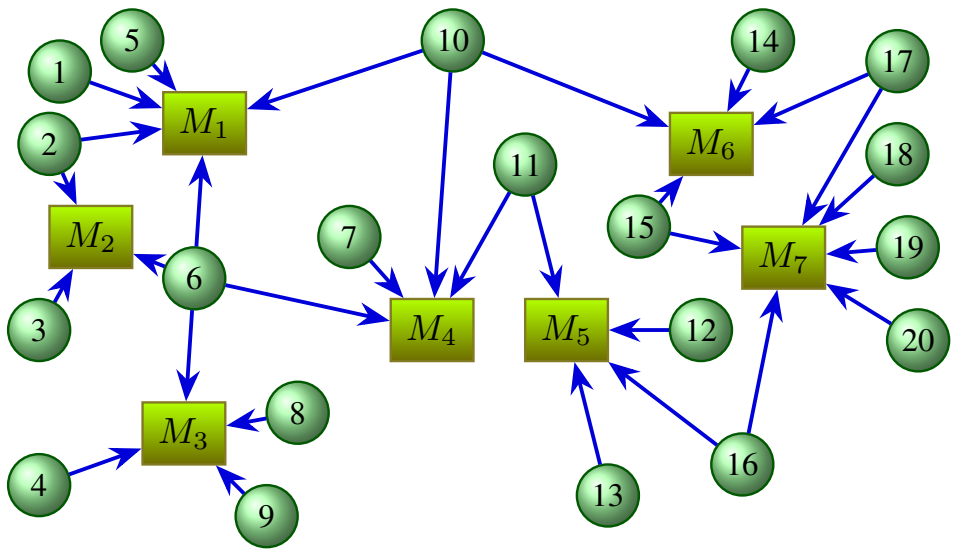
\begin{figure}[t]
\centering
\scalebox{0.9}{\begin{tikzpicture}[
    scale=0.76,
    transform shape,
    company/.style={
        circle, draw=green!35!black, line width=.5pt,
        shading=ball, ball color=green!35,
        minimum size=6mm, inner sep=0pt, font=\small
    },
    market/.style={
        rectangle, draw=olive!80!black, line width=.5pt,
        top color=yellow!70!green, bottom color=olive!85!black,
        minimum width=8mm, minimum height=6mm,
        inner sep=1pt, font=\normalsize
    },
    edge/.style={->, >=Stealth, blue!85!black, line width=.8pt}
]

% Markets
\node[market] (M1) at (1.6,4.0) {$M_1$};
\node[market] (M2) at (0.5,2.9) {$M_2$};
\node[market] (M3) at (1.4,1.0) {$M_3$};
\node[market] (M4) at (3.8,2.0) {$M_4$};
\node[market] (M5) at (5.1,2.0) {$M_5$};
\node[market] (M6) at (6.5,3.8) {$M_6$};
\node[market] (M7) at (7.2,2.7) {$M_7$};

% Companies 1--10
\node[company] (1)  at (0.2,4.5) {1};
\node[company] (5)  at (0.9,4.8) {5};
\node[company] (2)  at (0.1,3.8) {2};
\node[company] (3)  at (0.0,2.0) {3};
\node[company] (4)  at (0.0,0.5) {4};
\node[company] (6)  at (1.5,2.5) {6};
\node[company] (7)  at (3.0,2.9) {7};
\node[company] (8)  at (2.5,1.2) {8};
\node[company] (9)  at (2.2,0.2) {9};
\node[company] (10) at (4.0,4.8) {10};

% Companies 11--20
\node[company] (11) at (4.7,3.6) {11};
\node[company] (12) at (6.4,2.0) {12};
\node[company] (13) at (5.5,0.4) {13};
\node[company] (14) at (7.0,4.8) {14};
\node[company] (15) at (5.8,3.0) {15};
\node[company] (16) at (6.8,0.7) {16};
\node[company] (17) at (8.3,4.6) {17};
\node[company] (18) at (8.3,3.7) {18};
\node[company] (19) at (8.4,2.8) {19};
\node[company] (20) at (8.5,1.9) {20};

% Edges
\draw[edge] (1) -- (M1);
\draw[edge] (5) -- (M1);
\draw[edge] (2) -- (M1);
\draw[edge] (6) -- (M1);
\draw[edge] (10) -- (M1);

\draw[edge] (2) -- (M2);
\draw[edge] (3) -- (M2);
\draw[edge] (6) -- (M2);

\draw[edge] (4) -- (M3);
\draw[edge] (6) -- (M3);
\draw[edge] (8) -- (M3);
\draw[edge] (9) -- (M3);

\draw[edge] (6) -- (M4);
\draw[edge] (7) -- (M4);
\draw[edge] (10) -- (M4);
\draw[edge] (11) -- (M4);

\draw[edge] (11) -- (M5);
\draw[edge] (12) -- (M5);
\draw[edge] (13) -- (M5);
\draw[edge] (16) -- (M5);

\draw[edge] (10) -- (M6);
\draw[edge] (14) -- (M6);
\draw[edge] (15) -- (M6);
\draw[edge] (17) -- (M6);

\draw[edge] (15) -- (M7);
\draw[edge] (16) -- (M7);
\draw[edge] (17) -- (M7);
\draw[edge] (18) -- (M7);
\draw[edge] (19) -- (M7);
\draw[edge] (20) -- (M7);

\end{tikzpicture}}
\caption{Networked Cournot game. An edge from company \(i\in \{1, \ldots, 20\}\) to market \(M_l\) \((l\in \{1, \ldots, 7\})\)
indicates that company \(i\) participates in market \(M_l\).}
\label{fig:cournot-network}
\end{figure}

We adapt the numerical setting of \cite{yi2019operator}. Specifically,
we consider a networked Cournot game with \(20\) companies and \(7\) markets,
as illustrated in \Cref{fig:cournot-network}. For each company \(i\), we set
\[
    \Omega_i=\{x_i\in\mathbb{R}^{n_i}:0\leq x_i\leq \Theta_i\},
\]
where every component of \(\Theta_i\) is independently drawn from
\([1,1.5]\). The capacity \(b_l\) of market \(M_l\) is independently drawn
from \([0.5,1]\).
%The local production cost of company \(i\) is defined by
%$
%    c_i(x_i)
%    =\pi_i\sum_{j=1}^{n_i}[x_i]^2_j+q_i^T x_i,
%$
%where
Moreover, \(\pi_i\) is independently drawn from \([1,8]\), \(d_l\) from \([1,5]\), \(\bar P_l\) from \([2.5,5]\), and each component of \(q_i\) from \([0.1,0.6]\).
%We employ the linear
%inverse demand function
%$
%    P(Ax)=\bar P-DAx,
%$
%where $
%    \bar P=\operatorname{col}(\bar P_1,\ldots,\bar P_7),
%    D=\operatorname{diag}(d_1,\ldots,d_7).
%$
%The entries \(\bar P_m\) and \(d_m\) are independently drawn from
%\([2,4]\) and \([0.5,1]\), respectively.

We compare RIC-ADMM with $(\gamma,\theta)=(1,1)$, $(1.6,0.4)$, and $(1.6,1.6)$, and FB. As in
\Cref{sub:robot}, we set $c=1/6$ and choose $\beta_i$ as the Lipschitz constant of $\nabla_i J_i$ with respect
to $x_i$. The four methods, i.e., RIC-ADMM with $(\gamma,\theta)=(1,1)$, $(1.6,0.4)$, $(1.6,1.6)$, and FB, terminate after 766, 1300, 611,
and 17119 iterations, respectively. Among the four methods, RIC-ADMM with $\gamma=\theta=1.6$
requires the fewest iterations, reducing the number of iterations
by approximately 20.2\% compared with RIC-ADMM with $\gamma=\theta=1$
and by 96.4\% compared with FB, whereas RIC-ADMM with $\gamma=1.6$ and $\theta=0.4$ requires more iterations than RIC-ADMM with $\gamma=\theta=1$.

\begin{figure}[t]
\centering
% AIC-ADMM numerical results (stopping criterion r_k<=1e-5): top vs. iteration, bottom vs. CPU time.
% Needs \usepackage{pgfplots}, \usetikzlibrary{calc}. Styles in plotstyle.tex.
\input{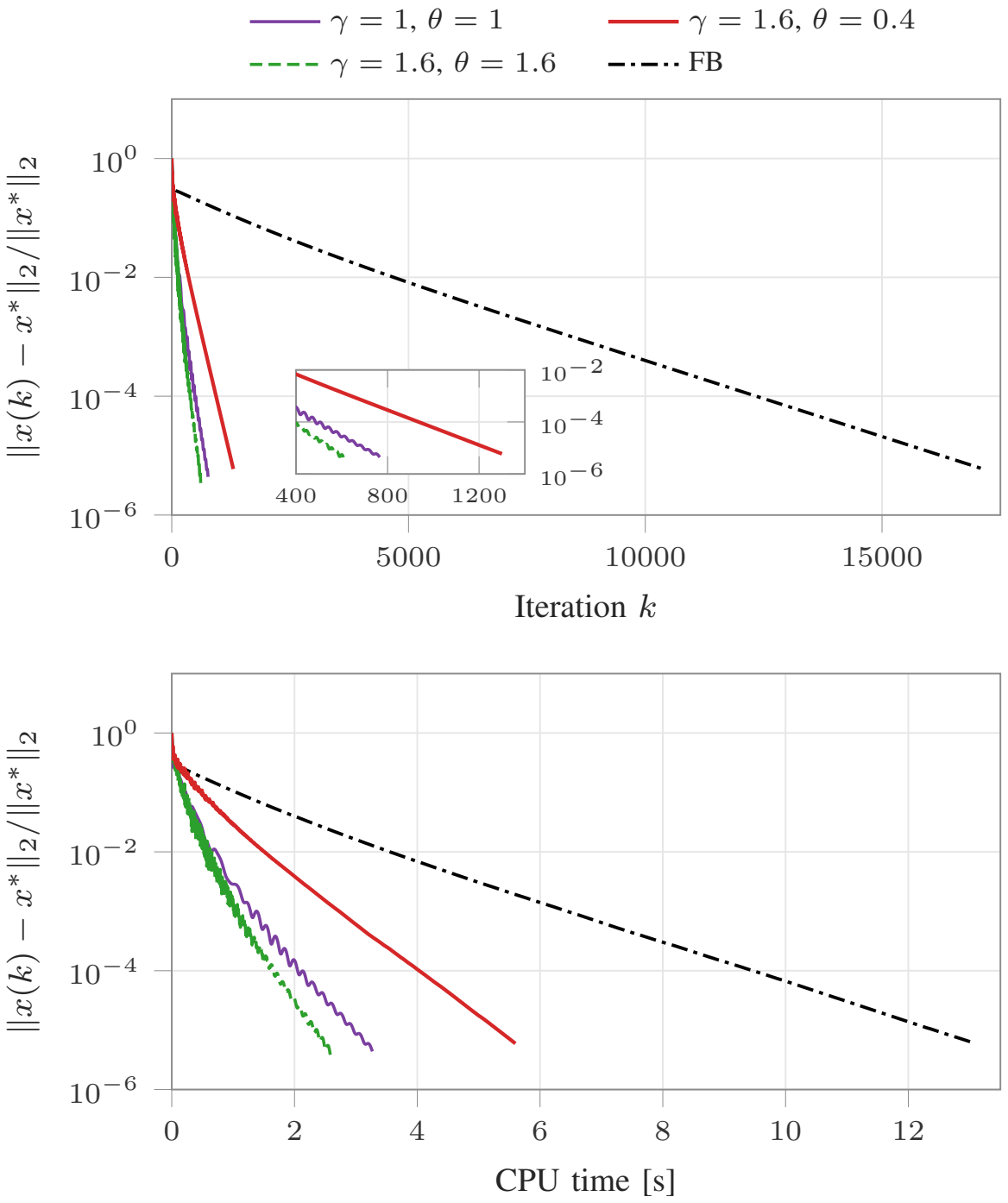}

\scalebox{0.9}{\begin{tikzpicture}
\begin{semilogyaxis}[nmaxis, name=nmI, xmin=0, xmax=17500, ymin=1e-6, ymax=1e1, ytick={1e-6,1e-4,1e-2,1e0}, xlabel={Iteration $k$}, ylabel={$\|x(k)-x^*\|_2/\|x^*\|_2$}, nmlegend]
% legend in reading order; curves drawn FB first so the AIC-ADMM curves stay on top
\addlegendimage{nmA}\addlegendentry{$\gamma=1$, $\theta=1$}
\addlegendimage{nmB}\addlegendentry{$\gamma=1.6$, $\theta=0.4$}
\addlegendimage{nmC}\addlegendentry{$\gamma=1.6$, $\theta=1.6$}
\addlegendimage{nmF}\addlegendentry{FB}
\addplot[nmF, forget plot] table[x=k,y=rel]{cournot/fb.dat};
\addplot[nmA, forget plot] table[x=k,y=rel]{cournot/g1t1.dat};
\addplot[nmC, forget plot] table[x=k,y=rel]{cournot/g1p6t1p6.dat};
\addplot[nmB, forget plot] table[x=k,y=rel]{cournot/g1p6t0p4.dat};
\end{semilogyaxis}
\begin{semilogyaxis}[nminset, at={($(nmI.south west)!0.15!(nmI.south east)+(0,0.35cm)$)}, anchor=south west, xmin=400, xmax=1400, ymin=1e-6, ymax=1e-2, ytick={1e-6,1e-4,1e-2}, xtick={400,800,1200}]
\addplot[nmA] table[x=k,y=rel]{cournot/g1t1.dat};
\addplot[nmC] table[x=k,y=rel]{cournot/g1p6t1p6.dat};
\addplot[nmB] table[x=k,y=rel]{cournot/g1p6t0p4.dat};
\end{semilogyaxis}
\begin{scope}[yshift=-0.40\linewidth-1.35cm]
\begin{semilogyaxis}[nmaxis, name=nmT, xmin=0, xmax=13.5, ymin=1e-6, ymax=1e1, ytick={1e-6,1e-4,1e-2,1e0}, xlabel={CPU time [s]}, ylabel={$\|x(k)-x^*\|_2/\|x^*\|_2$}]
\addplot[nmF] table[x=t,y=rel]{cournot/fb.dat};
\addplot[nmA] table[x=t,y=rel]{cournot/g1t1.dat};
\addplot[nmC] table[x=t,y=rel]{cournot/g1p6t1p6.dat};
\addplot[nmB] table[x=t,y=rel]{cournot/g1p6t0p4.dat};
\end{semilogyaxis}
\end{scope}
\end{tikzpicture}}
\caption{Relative error $\|x(k)-x^*\|_2/\|x^*\|_2$ versus the iteration $k$ (top) and the CPU time (bottom) for RIC-ADMM with different $(\gamma,\theta)$ and FB in the networked Cournot game. The inset in the top panel zooms in on the final iterations of RIC-ADMM.}\label{fig:cournot_convergence}
\end{figure}

\begin{figure}[t]
\centering
% y-axis label of the plot, in the notation of this paper (default in the plot file: \|Ax(k)-r\|_2)
\providecommand{\cournotresidual}{}\renewcommand{\cournotresidual}{$\|Bx(k)-b\|_2$}
% AIC-ADMM numerical results (stopping criterion r_k<=1e-5): top vs. iteration, bottom vs. CPU time.
% Needs \usepackage{pgfplots}, \usetikzlibrary{calc}. Styles in plotstyle.tex.
\input{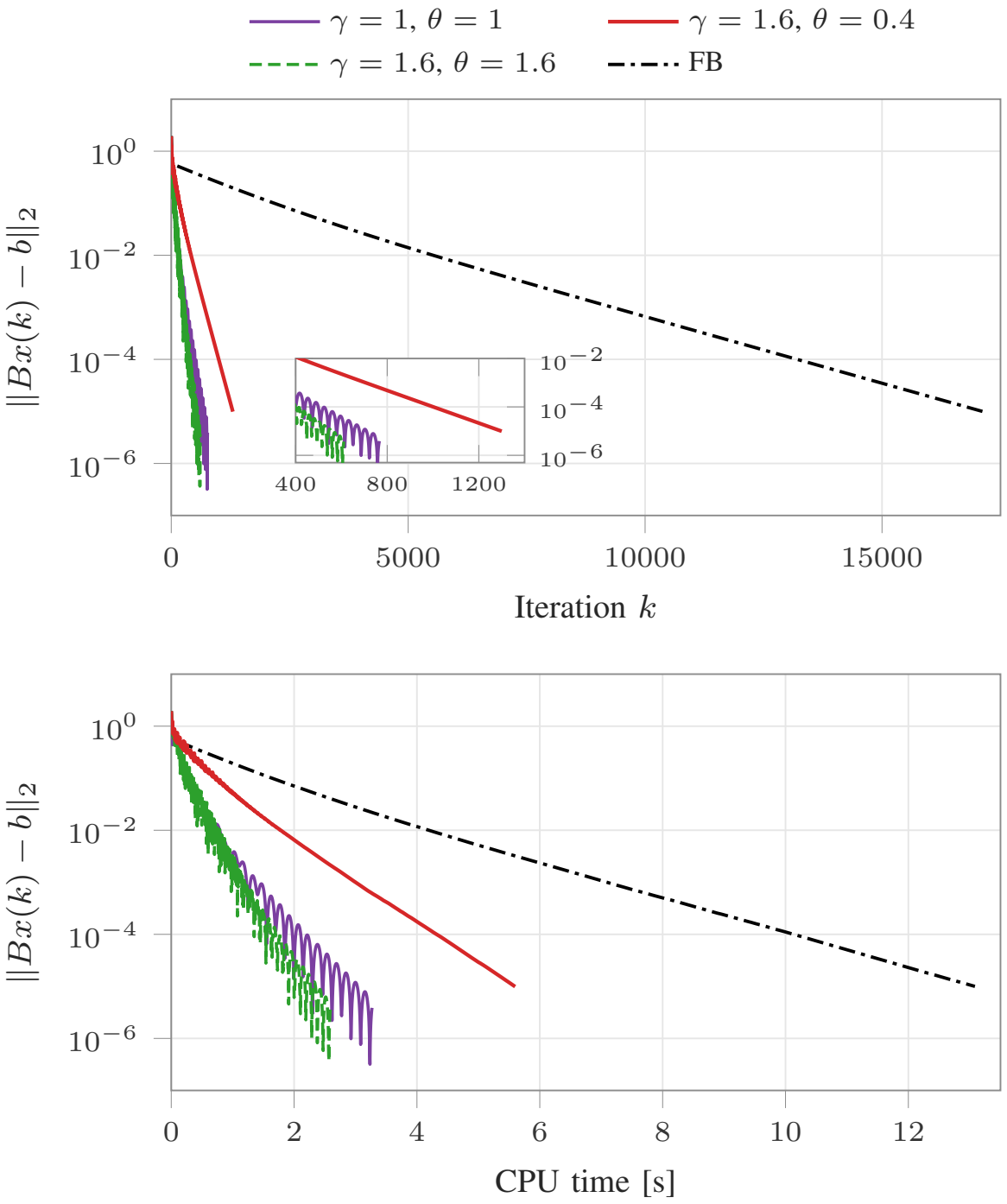}
% y-axis label; a paper can redefine it before \input (e.g. \|Bx(k)-b\|_2)
\providecommand{\cournotresidual}{$\|Ax(k)-r\|_2$}

\scalebox{0.9}{\begin{tikzpicture}
\begin{semilogyaxis}[nmaxis, name=nmI, xmin=0, xmax=17500, ymin=1e-7, ymax=1e1, ytick={1e-6,1e-4,1e-2,1e0}, xlabel={Iteration $k$}, ylabel={\cournotresidual}, nmlegend]
% legend in reading order; curves drawn FB first so the AIC-ADMM curves stay on top
\addlegendimage{nmA}\addlegendentry{$\gamma=1$, $\theta=1$}
\addlegendimage{nmB}\addlegendentry{$\gamma=1.6$, $\theta=0.4$}
\addlegendimage{nmC}\addlegendentry{$\gamma=1.6$, $\theta=1.6$}
\addlegendimage{nmF}\addlegendentry{FB}
\addplot[nmF, forget plot] table[x=k,y=feas]{cournot/fb.dat};
\addplot[nmA, forget plot] table[x=k,y=feas]{cournot/g1t1.dat};
\addplot[nmC, forget plot] table[x=k,y=feas]{cournot/g1p6t1p6.dat};
\addplot[nmB, forget plot] table[x=k,y=feas]{cournot/g1p6t0p4.dat};
\end{semilogyaxis}
\begin{semilogyaxis}[nminset, at={($(nmI.south west)!0.15!(nmI.south east)+(0,0.45cm)$)}, anchor=south west, xmin=400, xmax=1400, ymin=5e-7, ymax=1e-2, ytick={1e-6,1e-4,1e-2}, xtick={400,800,1200}]
\addplot[nmA] table[x=k,y=feas]{cournot/g1t1.dat};
\addplot[nmC] table[x=k,y=feas]{cournot/g1p6t1p6.dat};
\addplot[nmB] table[x=k,y=feas]{cournot/g1p6t0p4.dat};
\end{semilogyaxis}
\begin{scope}[yshift=-0.40\linewidth-1.35cm]
\begin{semilogyaxis}[nmaxis, name=nmT, xmin=0, xmax=13.5, ymin=1e-7, ymax=1e1, ytick={1e-6,1e-4,1e-2,1e0}, xlabel={CPU time [s]}, ylabel={\cournotresidual}]
\addplot[nmF] table[x=t,y=feas]{cournot/fb.dat};
\addplot[nmA] table[x=t,y=feas]{cournot/g1t1.dat};
\addplot[nmC] table[x=t,y=feas]{cournot/g1p6t1p6.dat};
\addplot[nmB] table[x=t,y=feas]{cournot/g1p6t0p4.dat};
\end{semilogyaxis}
\end{scope}
\end{tikzpicture}}
\caption{Feasibility residual $\|Bx(k)-b\|_2$ versus the iteration $k$ (top) and the CPU time (bottom) for RIC-ADMM with different $(\gamma,\theta)$ and FB in the networked Cournot game. The inset in the top panel zooms in on the final iterations of RIC-ADMM.}\label{Fig:cournot_feasibility}
\end{figure}

\Cref{fig:cournot_convergence,Fig:cournot_feasibility} show the relative error
$\|x(k)-x^*\|_2/\|x^*\|_2$ and the constraint residual $\|Bx(k)-b\|_2$, respectively, versus the iteration $k$ and the CPU time. When RIC-ADMM with $\gamma=\theta=1.6$ terminates,
the relative error of FB is still approximately $1.87\times10^{-1}$. Moreover, RIC-ADMM attains feasibility much faster than FB. Specifically, when RIC-ADMM with $\gamma=\theta=1.6$ terminates with a feasibility
residual of $3.70\times10^{-6}$, the feasibility residual
of FB is still approximately $3.45\times10^{-1}$.

%\begin{figure}[htbp]
%    \centering
%    \includegraphics[width=0.48\textwidth]{Figues/cournot_convergence.pdf}
%    \caption{Relative distance to the corresponding final iterate
%    and successive-iterate difference for RIC-ADMM with
 %   $\gamma=1.6$, RIC-ADMM with $\gamma=1$, and FB.}
 %   \label{fig:cournot_convergence}
%\end{figure}

\section{Conclusion}\label{Sub:conc}

We proposed a relaxed inexact consensus ADMM (RIC-ADMM) for semi-distributed (variational) GNE seeking with shared affine equality constraints under partial-decision information. The algorithm combines inexact primal updates with an extrapolation of the primal variables and the consensus multipliers and a separate relaxation of the common multiplier. Under suitable assumptions, the proposed algorithm converges to the unique v-GNE, and a worst-case convergence rate $\mathcal O(1/k)$ holds. The experiments on multi-robot placement and a networked Cournot game confirm that suitable choices of the relaxation parameters $(\gamma,\theta)$ reduce the number of iterations and the CPU time considerably compared with the standard choice $\gamma=\theta=1$ and with the forward-backward method, while the best choice of $(\gamma,\theta)$ is problem dependent.

Future work will address shared inequality constraints $Bx \leq b$ and, more generally, nonlinear coupling constraints; already for affine inequality constraints, the identity \eqref{Eq:lambda} no longer holds.

\appendices
\section{Proof of \Cref{Prop:kktx(k)}}\label[appendix]{app:kktx(k)}
\begin{proof}
    If $r_k=0$, then, since the graph is connected by \Cref{Ass:connectedGraph}, we have for all $i,j\in V$:
    \begin{equation*}
        y^i(k)=x^i(k-1), \quad By(k)-b=0, \quad y^i(k)=y^j(k),
    \end{equation*}
    and thus $x^i(k-1)=x^j(k-1)$.
    Then, by Steps \ref{Item:explolation} and \ref{Item:lambda}, we have
    \begin{equation*}
        x^i(k)= x^i(k-1), \quad \lambda(k)=\lambda(k-1).
    \end{equation*}
   Therefore, $x^i(k)=y^i(k)$ for all $i\in V$ and thus $x(k)=y(k)$, which implies $Bx(k)-b=0$. Meanwhile, for any $i,j\in V$,
   \begin{equation*}
       x^i_j(k)=y^i_j(k)=y^j_j(k),
   \end{equation*}
   and thus for every $i\in V$,
   \begin{equation*}
   \begin{aligned}
       x^i(k)&=(x^i_1(k), x^i_2(k), \ldots, x^i_N(k))\\
       & = (y^1_1(k), y^2_2(k), \ldots, y^N_N(k))=y(k)=x(k).
       \end{aligned}
   \end{equation*}
   Based on the above results, \eqref{Eq:y_-i} implies
   \begin{equation*}
   \begin{aligned}
       0&=-x^i_{-i}(k-1)+\frac{1}{|N_i|}\sum_{j\in N_i} x^j_{-i}(k-1)\\
       &\quad - \frac{1}{c|N_i|} \sum_{j\in N_i} \left( u_{-i}^{ij}(k)+v_{-i}^{ji}(k)\right)\\
       &=- \frac{1}{c|N_i|}\sum_{j\in N_i} \left( u_{-i}^{ij}(k)+v_{-i}^{ji}(k)\right).
       \end{aligned}
   \end{equation*}
   Hence, $w^i_{-i}(k)=\sum_{j\in N_i} \left( u_{-i}^{ij}(k)+v_{-i}^{ji}(k)\right)=0$ for all $i\in V$, i.e., $w^s_i(k)=0$ for all $i\in V$ and $s\neq i$. Together with \Cref{Lem:sumw}, we obtain $w^i_i(k)=-\sum_{s\neq i}w^s_i(k)=0$, i.e.,
   \begin{equation*}
       \sum_{j\in N_i} \left( u_{i}^{ij}(k)+v_{i}^{ji}(k)\right)=0.
   \end{equation*}
   Hence, the optimality condition of \eqref{Eq:y_i} yields
   \begin{equation*}
   \begin{aligned}
       0&\in \mathcal N_{\Omega_i} (y_i^i(k))+ \nabla_iJ_i(x^i(k-1))+B_i^T \lambda(k-1)\\
       & =\mathcal N_{\Omega_i} (x_i^i(k))+ \nabla_iJ_i(x^i(k))+B_i^T \lambda(k)\\
       & =\mathcal N_{\Omega_i} (x_i(k))+ \nabla_iJ_i(x(k))+B_i^T \lambda(k) \quad \forall i\in V,
       \end{aligned}
   \end{equation*}
  which means that $x(k)$ is a KKT point of \eqref{Eq:P}.
\end{proof}

\section{Proof of \Cref{Lem:Hpsd}}\label[appendix]{app:Hpsd}
\begin{proof}
    For any $0 \neq \underline x := \text{col} (x^1, \ldots, x^N)\in \mathbb R ^{Nn}$ with arbitrary $x^i \in \mathbb R^n$ for each $i\in V$,
    \begin{equation}\label{Eq:H_circlex}
    \begin{aligned}
        \underline x ^T \bar Q \underline x &= \sum_{i\in V}|N_i|{x^i}^T{x^i} + 2 \sum_{\{i,j\}\in \mathcal E} {x^i}^T {x^j}\\
         &= \sum_{\{i,j\}\in \mathcal E}\big({x^i}^T{x^i}+{x^j}^T{x^j} + 2  {x^i}^T {x^j}\big)\\
         &= \sum_{\{i,j\}\in \mathcal E} \|x^i+ x^j\|^2 \geq 0,
        \end{aligned}
     \end{equation}
     and
     \begin{equation}\label{Eq:H_barB}
         \underline x ^T \bar G \underline x = \sum_{i\in V} \beta_i \|{x^i_i}\|^2.
     \end{equation}
     Since $c>0$ and $\beta_i>0 \ \forall i\in V$, $H$ is positive semi-definite. 

It remains to show that its null space is trivial. Suppose that
$\underline x^{T}H\underline x=0$. Since $\beta_i>0$ for all
$i\in V$ and $c>0$, it follows that
\begin{equation*}
x_i^i=0 \quad \forall i\in V,
\qquad
x^i=-x^j \quad \forall \{i,j\}\in\mathcal E.
\end{equation*}
Fix any $l,i\in V$. By the connectedness of the graph, there exists
a path from $l$ to $i$. Propagating the second relation along this
path yields
$x^l=\pm x^i$,
and hence
$ x_i^l=\pm x_i^i=0$.
Since $i\in V$ is arbitrary, all blocks of $x^l$ vanish, and thus
$x^l=0$. Since $l\in V$ is also arbitrary, we obtain
$\underline x=0$. Therefore, $\operatorname{Null}(H)=\{0\}$, and
$H$ is positive definite.
\end{proof}

\section{Proof of \Cref{Cor:terminates}} \label[appendix]{app:terminates}
\begin{proof}
    By \eqref{Eq:rk} and Step \ref{Item:lambda}, for any $k\in \mathbb N$, 
    \begin{equation*}
    \begin{aligned}
        r_k &\leq \max \Big\{ \|\underline x(k-1)-\underline y(k)\|, \frac{1}{c\theta} \|\lambda(k)-\lambda(k-1)\|, \\
        &\qquad\max_{\{i,j\}\in \mathcal E} \|y^i(k)-y^j(k)\|\Big\}.
        \end{aligned}
    \end{equation*}
    Then by \eqref{Eq:E}, we have
        \begin{equation}\label{Eq:L1}
    \begin{aligned}
        r_k^2 &\leq \max \Big\{ \|\underline x(k-1)-\underline y(k)\|^2, \frac{1}{c^2\theta^2} \|\lambda(k)-\lambda(k-1)\|^2,\\
        &\qquad\Big(\max_{\{i,j\}\in \mathcal E} \|y^i(k)-y^j(k)\|\Big)^2\Big\}\\
        & \leq \|\underline x(k-1)-\underline y(k)\|^2 + \frac{1}{c^2\theta^2} \|\lambda(k)-\lambda(k-1)\|^2 + E_k\\
        & \leq \max\Big\{1, \frac{1}{c^2\theta^2} \Big\} R_k=\eta_1 R_k
        \end{aligned}
    \end{equation}
    with 
    \begin{equation*}
        R_k:= \|\underline x(k-1)-\underline y(k)\|^2 + \|\lambda(k)-\lambda(k-1)\|^2+ E_k. 
    \end{equation*}

    On the other hand, \eqref{Eq:phi_dec} implies 
    \begin{equation*}
        R_k \leq \underbrace{\max \Big\{ \frac{2c\theta^2}{2-\theta}, \frac{2}{\tau_1}, \frac{2}{\tau_2}\Big\}}_{\eta_2} \left( \phi_{k-1}-\phi_k \right).
    \end{equation*}
    It follows from \eqref{Eq:L1} that
    \begin{equation*}
        r_k^2 \leq \eta_1\eta_2 \left( \phi_{k-1}-\phi_k \right) \quad \forall k\in \mathbb N.
    \end{equation*}
    Then, for every $K\geq 1$ we have
    \begin{equation*}
        \sum_{1\leq k\leq K} r_k^2\leq \eta_1\eta_2 \phi_0.
    \end{equation*}
    Consequently,
    \begin{equation*}
    \min _{1\leq k\leq K} r_k^2 \leq \frac{\eta_1\eta_2 \phi_0}{K},
    \end{equation*}
    i.e.,
     \begin{equation*}
    \min _{1\leq k\leq K} r_k \leq \sqrt{\frac{\eta_1\eta_2 \phi_0}{K}}.
    \end{equation*}
   Taking $K=K_{\mathrm{\epsilon}} \geq \eta_1\eta_2 \phi_0/{\mathrm{\epsilon}}^2$, we obtain
         \begin{equation*}
    \min _{1\leq k\leq K_{\mathrm{\epsilon}}} r_k \leq \sqrt{\frac{\eta_1\eta_2 \phi_0}{K_{\mathrm{\epsilon}}}} \leq {\mathrm{\epsilon}}.
    \end{equation*}
    Hence, there exists $\bar k\in\{1,\ldots,K_{\mathrm{\epsilon}}\}$ with $r_{\bar k}\leq\mathrm{\epsilon}$. This completes the proof.
\end{proof}
\bibliographystyle{IEEEtran}
\bibliography{References.bib}

\end{document}